\documentclass[11pt]{article}
\usepackage{amssymb,amsbsy,amsmath,amsfonts,amssymb,amscd,amsthm}
\usepackage{fullpage}
\usepackage{graphicx}
\usepackage{abstract}
\usepackage{mathrsfs}
\usepackage{bm}
\usepackage{enumitem}
\numberwithin{equation}{section}
\usepackage[T1]{fontenc}
\usepackage[toc,page]{appendix}
\usepackage{url}
\usepackage{courier}
\usepackage{mathtools}
\usepackage{xcolor}
\graphicspath{{./}{figures/}} 
\usepackage{tikz}
\usepackage{diagbox}
\usepackage{bm}
\usepackage{float}
\usetikzlibrary{matrix}
\usepackage{algorithm}
\usepackage{algpseudocode}
\numberwithin{algorithm}{section}

\usepackage{aliascnt}
\newtheorem{theorem}{Theorem}[section]
\newaliascnt{lemma}{theorem}
\newtheorem{lemma}[lemma]{Lemma}
\aliascntresetthe{lemma}
\newaliascnt{proposition}{theorem}
\newtheorem{proposition}[proposition]{Proposition}
\newtheorem{assumption}[theorem]{Assumption}
\aliascntresetthe{proposition}
\newaliascnt{corollary}{theorem}
\newtheorem{corollary}[corollary]{Corollary}
\aliascntresetthe{corollary}
\newaliascnt{remark}{theorem}
\newtheorem{remark}[remark]{Remark}
\aliascntresetthe{remark}
\newaliascnt{definition}{theorem}
\newtheorem{definition}[definition]{Definition}
\aliascntresetthe{definition}
\usepackage{hyperref}
\usepackage[capitalise]{cleveref}
\crefname{equation}{}{}
\Crefname{lemma}{Lemma}{Lemmas}
\Crefname{proposition}{Proposition}{Propositions}

\newcommand{\hx}{\hat{x}}
\newcommand{\lc}{\left(}
\newcommand{\rc}{\right)}

\def\sw{{\mathsf{w}}}

\newcommand{\ux}{{\underline x}}

\newcommand{\beq}{\begin{equation}}
\newcommand{\eeq}{\end{equation}}

\newcommand{\g}{\gamma}

\newcommand{\p}{\psi}

\theoremstyle{plain}

\title{Continuous-time heterogeneous agent models with recursive utility and preference for early resolution}
\author{Yves Achdou\thanks{Universit\'{e} de Paris Cit\'{e} and Sorbonne Universit\'{e}, CNRS, Laboratoire Jacques-Louis Lions,  achdou@ljll.univ-paris-diderot.fr}, \quad Qing Tang\thanks{School of Mathematics and Physics, China University of Geosciences (Wuhan),  tangqingthomas@gmail.com}}
\date{\today}
\begin{document}
\maketitle
\begin{abstract}
We study continuous-time heterogeneous-agent models with Epstein--Zin
recursive utility and preference for early resolution of uncertainty.
Our analysis relies on a monotone change of variables that yields
a more tractable Hamilton--Jacobi--Bellman system.
Using partial differential equation techniques, we establish the
concavity and local semiconvexity of the transformed value functions,
yielding their local $W^{2,\infty}$ regularity.
We then analyze the optimal saving policies and establish the
existence, uniqueness, and structure of solutions to the associated Fokker--Planck--Kolmogorov system.
Finally, we derive sufficient conditions for the existence of
stationary equilibria in the Aiyagari and Huggett models.
\end{abstract}

\section{Introduction}
Continuous-time heterogeneous-agent (HA) models provide a framework for studying
consumption and saving decisions, wealth distributions, and equilibrium interest
rates in economies with incomplete financial markets. The continuous-time
formulation of the Aiyagari--Bewley--Huggett models \cite{aiyagari1994,huggett1993}, as studied in \cite{achdou2022income}, leads to a coupled system of
Hamilton--Jacobi--Bellman (HJB) and Fokker--Planck--Kolmogorov (FPK) equations. Agents face uninsurable idiosyncratic
income risk and borrowing constraints, and their individual consumption and
saving decisions jointly shape the invariant distribution of wealth and the equilibrium interest rate.\par
Most theoretical analyses of these models assume time-additive utility with
constant relative risk aversion (CRRA). In this specification, the coefficient
of relative risk aversion $\gamma$ equals the inverse of the elasticity of
intertemporal substitution (EIS) $\psi$. Epstein--Zin recursive utility
\cite{EZ1989}, building on preferences for the temporal resolution of uncertainty
\cite{kreps1978temporal}, separates these two parameters. In particular, agents
prefer early resolution of uncertainty when $\gamma\psi>1$. Such preferences
have played an important role in macroeconomics and finance, notably in the
literature on long-run risks and asset pricing \cite{bansal2004risks}.
In an incomplete-market economy, however, their implications for consumption
and saving depend jointly on risk aversion, the EIS, income dynamics, and
borrowing constraints; the direction of the saving response is not predetermined.

The interaction between recursive preferences and borrowing constraints is
particularly important for agents with low wealth, whose ability to smooth
consumption after adverse income shocks is limited. Their optimal saving
policies determine whether wealth tends to move toward or away from the
borrowing limit. The signs and zeros of these policies also influence the
existence and structure of wealth distributions, including the
possibility that probability measures exhibit a singular component concentrated at the borrowing limit. Thus the
qualitative analysis of individual decisions is essential for the study of
stationary equilibria.

In \cite{achdou2026continuous}, we studied the case in which agents prefer
\emph{late} resolution of uncertainty, establishing results on constrained
viscosity solutions, regularity, saving policies, and stationary equilibria. Computational methods have been developed in  \cite{achdou2026finite,tang2026comparison} for recursive utility HA models in both the late and early resolution regime. 
The present paper provides a theoretical analysis in the \emph{early}-resolution regime.
Some of the structural properties of the HJB system used in the late-resolution analysis are no longer
available in the presently studied regime. A monotone transformation makes it
possible to establish a comparison principle in the early-resolution case, \cite{tang2026comparison}, but further arguments are needed to investigate
the concavity and regularity of the value functions, the optimal saving
policies, and the resulting invariant measures.\par 

\medskip
\noindent\textbf{The household problem.}
 Each agent solves the following stochastic optimal control problem, taking as given an interest rate $r$,
\begin{equation}\label{control_problem}
v(x,y)=\max_{c_\tau}\, \mathbb{E}\left[\int_t^{\infty} f(c_\tau,v_\tau)\, d\tau \,\Big|\, \boldsymbol x_t=x,\ \boldsymbol y_t=y\right],
\qquad
\begin{cases}
d\boldsymbol x_\tau = (r\boldsymbol x_\tau+\boldsymbol y_\tau-c_\tau)\,d\tau, & \tau>t,\\
\boldsymbol x_\tau\ge \ux,
\end{cases}
\end{equation}
where $\boldsymbol x_\tau$ and $\boldsymbol y_\tau$ denote the agent's wealth and labor income, $c_\tau$ is the consumption control, and $v_\tau=v(\boldsymbol x_\tau,\boldsymbol y_\tau)$ is the value entering the aggregator $f$. The income process $\boldsymbol y_\tau$ is a two-state continuous-time Markov chain taking values $y_1<y_2$, with switching (Poisson) intensities $\lambda_1,\lambda_2>0$.\par

The Epstein--Zin recursive utility aggregator (cf.\ \cite{wang2016optimal}) is
\begin{equation} \label{EZ}
f(c,v)=\frac{\rho}{1-\p^{-1}} \frac{c^{1-\p^{-1}}-((1-\g)v)^\theta}
{((1-\g)v)^{\theta-1}}, \qquad
\theta=\frac{1-\p^{-1}}{1-\g},
\end{equation}
where $c$ denotes consumption, $v$ the value function, $\rho>0$ the subjective discount rate, $\psi$ the elasticity of intertemporal substitution (EIS), and $\gamma$ the coefficient of relative risk aversion. This recursive utility was introduced in discrete time in \cite{EZ1989}, with continuous-time formulations in \cite{duffie1992stochastic,duffie1992pde}; we follow the notation of \cite{pindyck2013economic,wang2016optimal}. A key feature of \cref{EZ} is the separation between risk aversion $\gamma$ and the EIS $\psi$; the time-additive CRRA specification is recovered when $\gamma=\psi^{-1}$ (equivalently $\theta=1$).

\begin{assumption}[Early-resolution regime]\label{ass:params}
Throughout this paper and unless otherwise specified, we assume
\begin{equation}\label{param-region}
\gamma>1, \qquad 0<\psi<1, \qquad \gamma\psi>1,
\end{equation}
equivalently $\gamma>1$ and $0<\theta<1$. 
\end{assumption}

\begin{assumption}\label{ass:params2}
Throughout this paper, we assume $$0<y_1<y_2,\quad 0<r\leq \rho,\quad \ux<0,\quad \rho\,\ux+y_1>0.$$
\end{assumption}
%

Since $\boldsymbol y_\tau$ takes two values, write $v_j(x):=v(x,y_j)$, $j=1,2$. The dynamic programming principle leads to the coupled system of Hamilton--Jacobi--Bellman (HJB) equations
\begin{equation}\label{Eq: HJB}
0=\max_{c\ge0}\Big\{f(c,v_j)+(rx+y_j-c)Dv_j(x)\Big\}+\lambda_j\big(v_{\bar\jmath}(x)-v_j(x)\big),
\qquad j\in\{1,2\},\ \bar\jmath=3-j,
\end{equation}
together with a state-constraint boundary condition at $x=\ux$: the state constraint $x\ge\ux$ is enforced by requiring
$
r\ux+y_j-c_j(\ux)\ge0,
$
which prevents the optimal drift from pushing wealth below the borrowing limit.\par
\medskip

In the present paper, a key step in the analysis is the change of variables
$$
 (1-\gamma)v_j(x)=\big(-w_j(x)\big)^{1/\theta},
 \qquad w_j(x)<0,\quad j=1,2.
$$
This transformation is monotone and yields an HJB system for
$w_j$ whose structure is more amenable to comparison and qualitative analysis.
Information about the regularity and concavity of the
transformed value functions is directly related to the properties of the saving policies
$s_j$. Their behavior at $\underline{x}$ is crucial for understanding whether the borrowing constraint binds. Establishing such properties is one of the main
mathematical challenges in the early-resolution regime.\par 
\medskip
\noindent\textbf{The stationary mean field game system.}
The Aiyagari model is formulated as a mean field game (MFG) system consisting of the HJB equations for optimal consumption, the stationary Fokker--Planck--Kolmogorov (FPK) equations for the distribution of agents, and a capital-market-clearing condition. More precisely, the system is
\begin{equation}\label{MFG}
\left\{\begin{aligned}
&(i)\quad &&0 = \max_{c\ge 0} \left\{ f(c,v_j) +(r^*x+y_j - c)Dv_j(x) \right\}+\lambda_j(v_{\bar \jmath}(x)-v_j(x)),\\
&&&c_{j}^*(x)=\mathop{\arg \max}\limits_{c\ge 0} \left\{ f(c,v_j) +(r^*x+y_j - c)Dv_j(x) \right\},\\
&(ii)&&- \frac{\partial}{\partial x} \left[ (r^*x+y_j - c_{j}^*(x)) m_j\right]+\lambda_{\bar \jmath}m_{\bar \jmath}-\lambda_jm_j=0,\quad \sum_{j\in \{1,2\}}m_j([\ux,+\infty))=1,\\
&(iii)&& \sum_{j\in \{1,2\}}\int_{x\geq \ux}xdm_j=N\left(\frac{A\alpha}{r^*+\delta}\right)^{\frac{1}{1-\alpha}}.
\end{aligned}\right.
\end{equation}
In \cref{MFG}, the asset $x$ is interpreted as an homogeneous physical capital and $m_j$ denotes the
stationary wealth distribution in income state $y_j$. The pair $(m_1,m_2)$ solves the system of FPK equations $(ii)$ in the sense of distributions. The total factor productivity (TFP) and the capital depreciation rate are respectively denoted by $A>0$ and $\delta>0$. The aggregate labor $N$ is given by 
\beq\label{Eq: def N}
N[m]=\sum_{j\in \{1,2\}}y_jm_j([\ux,+\infty)).
\eeq
For each $r\in(0,\rho)$, the HJB system $(i)$ determines the value
functions $v^{(r)}=(v_1^{(r)},v_2^{(r)})$ and the associated optimal
consumption policies $c^{(r)}=(c_1^{(r)},c_2^{(r)})$. Solving the FPK system $(ii)$ gives the stationary wealth
distribution $m^{(r)}=(m_1^{(r)},m_2^{(r)})$. This sequence of steps is summarized by
\begin{equation}\label{Eq: household flow}
 r\ \longrightarrow\ v^{(r)}\ \longrightarrow\ c^{(r)}
 \ \longrightarrow\ m^{(r)}\ \longrightarrow\ \mathcal K[r],
\end{equation}
where the aggregate capital supply is defined by
 \beq
 \mathcal{K}[r]=K[m^{(r)}]=\sum_{j\in \{1,2\}}\int_{x\geq \ux}xdm^{(r)}_j.
 \eeq
 The production in the economy is described using the Cobb-Douglas production function $\textbf{F}$ such that $\textbf{F}(K,N)=AK^{\alpha}N^{1-\alpha}$ with $0<\alpha<1$, where $K$ is the aggregate capital demand. The profit of the producer is $\textbf{F}(K,N)-(r+\delta)K-wN$ where $w$ is the wage. Here we normalize the wage to unity, i.e. $w=1$. The producer chooses a level of capital demand $\mathcal{K}_d[r]$ such that 
\begin{equation}\label{F}
\mathcal{K}_d[r]=\mathop{\arg\max}\limits_{K}\left\{\textbf{F}(K,N)-(r+\delta)K\right\}=N\left(\frac{A\alpha}{r+\delta}\right)^{\frac{1}{1-\alpha}}.
\end{equation}
The stationary Aiyagari model is described by an equilibrium interest rate $r^*$ such that $\mathcal{K}[r^*]=\mathcal{K}_d[r^*]$ and $c_j^*=c_j^{(r^*)}$. This leads to $(iii)$ in \cref{MFG} and equivalently 
\begin{equation}\label{Aiyagari}
(iii_A)\qquad r^*=A\alpha \left(\frac{\mathcal{K}[r^*]}{N}\right)^{\alpha-1}-\delta=A\alpha \left(\frac{K[m^{(r^*)}]}{N}\right)^{\alpha-1}-\delta. 
\end{equation}
Finally, from the FPK system, the normalization condition and \cref{Eq: def N} we deduce that
\beq\label{normal N}
m_j([\ux,+\infty))=\frac{\lambda_{\bar \jmath}}{\lambda_j+\lambda_{\bar \jmath}}, \quad N[m]=\frac{y_{\bar \jmath}\lambda_j}{\lambda_j+\lambda_{\bar \jmath}}+\frac{y_j\lambda_{\bar \jmath}}{\lambda_j+\lambda_{\bar \jmath}}.
\eeq
In the Huggett model, households trade a risk-free asset with an exogenously prescribed net supply $B\geq 0$. The stationary MFG
system for the Huggett model consists of $(i)$ and $(ii)$ in \cref{MFG}, together with the market-clearing condition
\begin{equation}\label{Huggett}
(iii_H)\qquad\mathcal K[r^*]=\sum_{j\in \{1,2\}}\int_{x\geq\ux}x\,dm_j^{(r^*)}(x)=B.
\end{equation}
The case $B=0$ corresponds to the classical Huggett model.\par
\medskip
\noindent\textbf{Related literature.}
For a general background on Bewley--Huggett--Aiyagari models,
we refer to the monograph by Ljungqvist and Sargent
\cite{ljungqvist2018recursive}. Wang \cite{wang2003caballero,wang2007equilibrium} studies equilibrium
interest rates and wealth distributions under exponential utility, while
Wang, Wang, and Yang \cite{wang2016optimal} investigate optimal consumption
and precautionary saving under Epstein--Zin recursive utility in continuous
time. A related line of research concerns robustness to model
misspecification \cite{hansen2008robustness} and its implications for
wealth and consumption inequality \cite{kasa2018risk,luo2020ambiguity}.
In the discrete-time setting, the relationship between attitudes towards
risk, precautionary saving, and stationary equilibria has been investigated
in \cite{ma2026risk}.\par

In discrete-time dynamic programming with recursive preferences,
a fruitful approach consists in transforming the Bellman equation
into an equivalent functional equation with more tractable structural
properties. Such transformations, combined with monotonicity and
order-theoretic arguments, have been exploited to establish
well-posedness and convergence of iterative algorithms; see
\cite{ma2021dynamic,peng2026dynamic,Sargent2025,stachurski2026isomorphic}.
We also refer to \cite{BOROVICKA2020} for a general operator-theoretical approach for studying the well-posedness of
Epstein--Zin recursive utility in discrete time.
Our change-of-variable technique is closely related in spirit to
these approaches. The mathematical setting, however, is substantially
different: the transformation is applied to HJB equations subject to state constraints, whose analysis relies
on viscosity solution techniques and PDE arguments.\par
The study of HJB equations with recursive utility goes back to
\cite{duffie1992stochastic,duffie1992pde,alvarez1996viscosity}. Our analytical framework
builds on the theory of mean field games,
\cite{MR2295621,achdou2021mean}, the notion of constrained viscosity
solutions \cite{alvarez1997convex,bardi1997optimal,capuzzo1990hamilton,soner1986optimal,soner1986optimal2} and the viscosity solution framework for coupled systems \cite{briani2012approximation}. The continuous-time formulation of HA models developed
in \cite{achdou2022income} has paved the way for a PDE approach to the
existence and characterization of stationary equilibria. Further
contributions to the mathematical analysis of these models with
CRRA utility can be found in \cite{camilli2025semi,hofer2025price,shigeta2023existence}. Numerical methods for the associated mean field game systems have been
developed in \cite{achdou2022income,camilli2025semi}. The mathematical analysis of continuous-time HA models was extended to recursive utility in the late-resolution regime in \cite{achdou2026continuous}. In \cite{achdou2026finite,tang2026comparison}, we extended finite difference and semi-Lagrangian methods to HA models with recursive utility. We also refer to
\cite{Bhandari_2026} for recent numerical work on HA models with recursive preferences.\par 
Finally, a growing body of literature is devoted to the development of numerical methods, including master equation approaches and reinforcement learning techniques, for HA models with aggregate risk
\cite{achdou2026mastering,achdou2022simulating,bilal2023solving,gu2024global,yang2025structural}.
Extending these models to incorporate recursive utility would provide a framework for investigating the interplay between aggregate risk, wealth heterogeneity, and preferences for the timing of uncertainty resolution.\par 
This paper is organized as follows. We first discuss preliminary notions and the transformed HJB system. We then investigate on the regularity of the value functions and the optimal saving policies, followed by the FPK equations and invariant measures. Finally, we study the stationary equilibrium problem.

\section{Preliminaries}\label{sec:prelim}
It is convenient to isolate the linear-in-$v$ part of $f$. Set
\begin{equation}\label{Eq: flow decomp}
\begin{aligned}
\zeta:=\frac{\rho}{\theta}, \quad
f(c,v)=\mathcal F(c,v)-\zeta\, v, \quad
\mathcal F(c,v):=\frac{\rho}{1-\p^{-1}}\,\frac{c^{1-\p^{-1}}}{\big((1-\g)v\big)^{\theta-1}}.
\end{aligned}
\end{equation}
With this decomposition, \cref{Eq: HJB} becomes
\begin{equation}\label{HJB}
\begin{aligned}
\zeta\, v_j(x) ={}& \max_{c\ge0}\Big\{\mathcal F(c,v_j)+(rx+y_j-c)Dv_j(x)\Big\}+\lambda_j\big(v_{\bar\jmath}(x)-v_j(x)\big)\\
= {}& H(x,y_j,v_j,Dv_j(x))+\lambda_j\big(v_{\bar\jmath}(x)-v_j(x)\big),
\end{aligned}
\end{equation}
where the Hamiltonian is, for $p\ge0$,
\begin{equation}\label{def H}
H(x,y,v,p) = (rx+y)\,p + \frac{\rho^\p}{\p-1}\,p^{1-\p}\big((1-\g)v\big)^{\frac{1-\g\p}{1-\g}},
\end{equation}
and $H(x,y,v,p):=+\infty$ for $p<0$. The optimal consumption (away from the borrowing limit), obtained from the first-order condition of the maximization in \cref{HJB}, is
\begin{equation}\label{c optimal}
c_j(x)=\rho^\p\,\big(Dv_j(x)\big)^{-\p}\,\big((1-\g)v_j(x)\big)^{\frac{1-\g\p}{1-\g}}.
\end{equation}
These identities \cref{Eq: flow decomp}--\cref{c optimal} hold regardless of whether $\theta\lessgtr1$; what \emph{does} depend on the regime is the sign of the various derivatives of $\mathcal F$ and $H$ with respect to $v$.\par
We summarize the notation in \Cref{tab1} below. 
\begin{table}[h!]
    \centering
    \caption{Symbols}
    \label{tab1}
    \begin{tabular}{l c c}
        \hline
        Subjective discount rate & $\rho>0$\\
        Risk aversion  & $\gamma>1$  \\
        Elasticity of intertemporal substitution (EIS) &$0<\psi<1$\\
        A parameter arising in Epstein-Zin utility &$0<\theta:=\frac{1-\p^{-1}}{1-\g}<1$\\
        A convenient parameter &$\zeta:= \rho/\theta$\\
        A convenient parameter &$b:= \rho\left[\frac{r+\p(\rho-r)}{\rho}\right]^{\frac{1}{1-\p}}$\\
       \hline
    \end{tabular}
\end{table}

We observe that the aggregator $\mathcal F$ is increasing and convex in $v$ under Assumption~\ref{ass:params}. In the late-resolution regime $\theta>1$ ($\gamma\psi<1$), $\mathcal F$ is decreasing in $v$ and jointly concave in $(c,v)$.

We observe that the existence of a viscosity solution to \cref{Eq: HJB}, in the early resolution case, has been proved in \cite[Proposition 2.15]{achdou2026finite} with a fixed point method. 
\begin{proposition}\label{Prop: v sol early}
There exists at least one bounded negative constrained viscosity solution $(v_1,v_2)$ to the system
\cref{Eq: HJB}.
\end{proposition}
We perform the change of variables, introduced in \cite{tang2026comparison},
\begin{equation}\label{Eq: v to w}
(1-\g)v_j = (-w_j)^{1/\theta}, \qquad j=1,2,
\end{equation}
equivalently
\begin{equation}\label{cov2}
w_j := -\big((1-\g)v_j\big)^{\theta}.
\end{equation}
Since $1-\g<0$, $\theta>0$, and $v_j<0$, we have $w_j<0$. Moreover $v\mapsto -((1-\g)v)^\theta$ is an increasing transformation of $v$, so $w_j$ inherits monotonicity in $x$ from $v_j$.\par
The following elementary function is important for the analysis of the HJB equation in the case $0<\theta<1$. For $z_1,z_2>0$ we define
\begin{equation}\label{Phi-def}
\Phi(z_1,z_2) := z_1^{1-1/\theta}\,z_2^{1/\theta}.
\end{equation}
This will play the role of the switching/coupling nonlinearity between the two income states.\par
\begin{lemma}\label{lem:Phi-convex}
The function $\Phi(z_1,z_2)=z_1^{1-1/\theta}z_2^{1/\theta}$ is jointly convex on $(0,\infty)^2$.
\end{lemma}
\begin{lemma}\label{lem:Phi-shift}
For $z_1,z_2>0$ and $\delta\ge0$,
\begin{equation}
\Phi(z_1+\delta,\,z_2+\delta) - \Phi(z_1,z_2) \ \le\ \delta.
\end{equation}
\end{lemma}
Since the transformation is smooth and strictly monotone increasing, we observe it is equivalent that $(v_1,v_2)$ be a constrained viscosity solution to \cref{Eq: HJB}, and $(w_1,w_2)$ be a constrained viscosity solution to the following system: 
\begin{equation}\label{Eq: HJB-w}
\begin{aligned}
\rho\, w_j(x) ={}& \sup_{c\ge0}\Big\{ (rx+y_j-c)\,Dw_j(x) - \rho\, c^{1-\p^{-1}} \Big\}
\ -\theta\lambda_j(-w_j)^{1-1/\theta}\Big[(-w_{\bar\jmath})^{1/\theta}-(-w_j)^{1/\theta}\Big]\\
={}&\mathcal{H}(x,y_j,Dw_j(x))\ +\lambda_jR\lc w_j(x),w_{\bar\jmath}(x)\rc,\quad j=1,2,\,\,\bar\jmath=3-j,
\end{aligned}
\end{equation}
where we denote 
\begin{equation}\label{Eq: Rj}
R\lc w_j(x),w_{\bar\jmath}(x)\rc :=-\theta(-w_j)^{1-1/\theta}\Big[(-w_{\bar\jmath})^{1/\theta}-(-w_j)^{1/\theta}\Big].
\end{equation}
The system \cref{Eq: HJB-w} is subject to the state constraint $x\ge\ux$ and $r\ux+y_j-c_j(\ux)\ge0$. With \cref{Phi-def}, we have
\beq
R\lc w_j(x),w_{\bar\jmath}(x)\rc =-\ \theta \Big[w_j(x) + \Phi\big(-w_j(x),\,-w_{\bar\jmath}(x)\big)\Big].
\eeq
For brevity, we may also use the notation 
\beq\label{Eq: Rj 2}
R_j(\cdot):=R\lc w_j(\cdot),w_{\bar\jmath}(\cdot)\rc.
\eeq
The first-order condition in the maximization in \cref{Eq: HJB-w} gives the optimal consumption
\begin{equation}\label{Eq: c FOC}
c_j(x)=\left(\frac{Dw_j(x)}{\rho(\p^{-1}-1)}\right)^{-\p}.
\end{equation}
It is to be replaced by the constrained value $c_j(\ux)=r\ux+y_j$ whenever the unconstrained rule would violate the state constraint. The Hamiltonian in \cref{Eq: HJB-w} is given by 
\begin{equation}\label{Eq: H Dw}
  \mathcal{H}(x,y_j,p)=\left\{
      \begin{aligned}
     \quad (rx+y_j)p-\frac{1}{1-\psi}\left(\frac{\rho(1-\psi)}{\psi}\right)^\psi p^{1-\psi},\quad \quad & \text{if }\quad p\geq 0,\\
       +\infty, \quad \quad  & \text{if }\quad p< 0.
     \end{aligned}
   \right.
\end{equation}
The Hamiltonian $\mathcal{H}(x,y,p)$ is convex w.r.t. $p$, and for fixed $(x,y)$ attains its minimum at 
\beq\label{Eq: min p}
{p}_{\min}(x,y_j)=\frac{\rho(1-\psi)}{\psi}(rx+y_j)^{-1/\psi}. 
\eeq
\begin{remark}
When $\theta=1$ (i.e.\ $\gamma=\p^{-1}$), the term $R\lc w_j(x),w_{\bar\jmath}(x)\rc$ reduces to $(w_{\bar\jmath}-w_j)$, recovering the standard linear switching term in the time-additive CRRA case.
\end{remark}
Throughout the paper, viscosity subsolutions, supersolutions and solutions of the transformed HJB system are understood to take values in $(-\infty,0)^2$.
\begin{definition}\hfill\label{def vis sol w}
	\begin{itemize}
		\item[1.] An upper semicontinuous (u.s.c.) function $w=(w_1,w_2)$ is said to be a viscosity subsolution of \cref{Eq: HJB-w} at $x$, if whenever $\varphi$ is a smooth function and $w_j-\varphi$ has a local maximum at $x$, then
	\beq\label{Eq: sub}	
	\rho\, w_j(x) \leq \mathcal{H}(x,y_j,D\varphi(x))\ +\lambda_jR\lc w_j(x),w_{\bar\jmath}(x)\rc.
	\eeq	
		\item[2.] A lower semicontinuous (l.s.c.) function $w=(w_1,w_2)$ is said to be a viscosity supersolution of \cref{Eq: HJB-w} at $x$, if whenever $\varphi$ is a smooth function and $w_j-\varphi$ has a local  minimum at $x$, then
	\beq\label{Eq: super}
	\rho\, w_j(x) \geq \mathcal{H}(x,y_j,D\varphi(x))\ +\lambda_jR\lc w_j(x),w_{\bar\jmath}(x)\rc.
	\eeq	
	\item[3.] 	A continuous function $w$ is said to be a constrained viscosity solution to  system \cref{Eq: HJB-w} if $w$ is a viscosity supersolution in $(\ux,\infty)$ and a viscosity subsolution in $[\ux,\infty)$.
	\end{itemize}
\end{definition}

The following result from \cite{tang2026comparison} shows that the viscosity subsolution to \cref{Eq: HJB-w} lies below the supersolution. 
\begin{theorem}[Comparison principle]\label{Thm: comparison w}
Let $u=(u_1,u_2)$ and $w=(w_1,w_2)$ be bounded viscosity sub- and supersolutions of \cref{Eq: HJB-w}, extending the supersolution to $\ux$ as $$w_j(\ux)=\liminf_{x\downarrow \ux}w_j(x),$$ then
$u_j(x) \ \le\ w_j(x)$ for all $x\ge\ux,\ j=1,2$.
\end{theorem}

The following results have been proved in \cite{tang2026comparison}.
\begin{theorem}\label{Thm: sol w}
There exists a unique bounded constrained viscosity solution $w=(w_1,w_2)$ to the HJB system
\cref{Eq: HJB-w}. The function pair $v=(v_1,v_2)$ given by \cref{Eq: v to w} is the unique bounded
negative constrained viscosity solution to the HJB system \cref{Eq: HJB}.
\end{theorem}

\begin{proof}
We know from \cref{Prop: v sol early} that there exists $v=(v_1,v_2)$ which is a viscosity solution of \cref{Eq: HJB}. We infer there exists a viscosity solution $w$ of \cref{Eq: HJB-w} given by the change of variables \cref{Eq: v to w}, since this mapping is monotone increasing and differentiable. We know from \cref{Thm: comparison w} that $w$ is the unique solution of \cref{Eq: HJB-w}, hence $v$ is the unique solution of \cref{Eq: HJB}.
\end{proof}

\begin{proposition}\label{Prop: sub-super sol}
With the constant $b$ defined in \cref{tab1}, fix $\bar{y}\geq y_2$ and consider the functions
\beq\label{Eq: sub super}
\begin{aligned}
\underline{\sw}_1(x)=\underline{\sw}_2(x)=-(rx+y_1)^{1-\psi^{-1}},\quad
 \overline{\sw}_1(x)=\overline{\sw}_2(x)= -(b(x+\bar{y}/r))^{1-\psi^{-1}}.
\end{aligned}
\eeq
The pairs $(\underline{\sw}_1,\underline{\sw}_2)$ and $ (\overline{\sw}_1,\overline{\sw}_2)$ are respectively a subsolution of \cref{Eq: HJB-w} in $[\ux,+\infty)$ and a supersolution of \cref{Eq: HJB-w} in $(\ux,+\infty)$.
\end{proposition}
We can infer from \cref{Thm: comparison w}, \cref{Thm: sol w} and \cref{Prop: sub-super sol} the following barrier property.
\begin{proposition}\label{Prop: barrier}
The unique solution $(w_1,w_2)$ of \cref{Eq: HJB-w} satisfies $\underline{\sw}_j\leq w_j\leq \overline{\sw}_j$, $j\in \{1,2\}$.
\end{proposition}

\section{Analysis of the solution to the system of HJB equations}
\begin{proposition}\label{Prop: w concave}
The function $w_j$ is concave for $j\in \{1,2\}$.
\end{proposition}
The proof of \cref{Prop: w concave} relies on the convex envelope method developed in
\cite{alvarez1997convex} for second-order nonlinear elliptic
equations, which we adapt to the coupled system of first-order
HJB equations with state constraints arising in our
heterogeneous-agent model.
\begin{proof}
For $j\in \{1,2\}$, let $w_j^\star(x)$ be the concave envelope of $w_j$ on $[\ux,+\infty)$ defined by 
\beq\label{Eq: def concave env}
w_j^\star(x) := \sup\Big\{\tau\, w_j(x_1) + (1-\tau)\, w_j(x_2) \;:\; x = \tau x_1 + (1-\tau) x_2,\,\, x_1,x_2\geq \ux,\ \tau \in [0,1]\Big\}.
\eeq
By construction, $w_j^\star(x)$ is the smallest concave function above $w_j$ and there holds $w_j(\ux)=w^\star_j(\ux)$. From \cref{Prop: sub-super sol}, $\overline{\sw}_j$ is also a concave majorant of $w_j$, therefore we can infer
\beq\label{Eq: concave major}
\underline{\sw}_j(x)\leq w_j(x)\leq w_j^\star(x)\leq \overline{\sw}_j(x)\quad \forall x\in [\ux,+\infty).
\eeq
We observe from \cref{Eq: sub super} and \cref{Eq: concave major} that 
\beq\label{Eq: w star to 0}
\lim_{x\to +\infty}w_j^\star(x)=\lim_{x\to +\infty}w_j(x)=0.
\eeq
From \cref{Eq: concave major} we know $w_j^\star$ takes negative values. It then follows that $w_j^\star$ is strictly increasing. Indeed, otherwise there would exist $\ux\leq z_1<z_2$ such that $w_j^\star(z_2)\leq w_j^\star(z_1)$. By concavity of $w_j^\star$,
$$
w_j^\star(x)\leq w_j^\star(z_2)<0,
\quad \forall x>z_2,
$$
contradicting \cref{Eq: w star to 0}.\par
We aim to show $(w_1^\star,w_2^\star)$ is a subsolution of \cref{Eq: HJB-w} and eventually $w_j^\star=w_j$. Let $\varphi$ be a smooth function such that $w^\star_j(x)-\varphi(x)$ attains a local maximum at $\hx$. Since $w^\star_j$ is concave, 
\beq\label{Eq: affine supp}
w_j(z)\leq w_j^\star(z)\leq w_j^\star(\hx)+D\varphi(\hx)(z-\hx),\quad \forall z\geq \ux.
\eeq
We claim that $D\varphi(\hx)>0$, otherwise we infer from \cref{Eq: affine supp} that $w_j^\star(z)\leq w_j^\star(\hx)<0$ for all $z>\hx$, which is a contradiction with \cref{Eq: w star to 0}.\par
{\it{Step 1.}} We claim there exists $x_1,x_2\in [\ux,+\infty)$ and $\tau \in [0,1]$ such that, 
\beq\label{Eq: x1 x2}
\hx=\tau x_1+(1-\tau)x_2,\quad w_j^\star(\hx)=\tau w_j(x_1)+(1-\tau)w_j(x_2). 
\eeq
Let $x_1\leq x_2$, then $x_1\in [\ux,\hx]$ and we now show $x_2$ is finite. We consider two cases:
\begin{itemize}
\item[(1).] If $w_j(\hx)=w^\star_j(\hx)$, then we can take $x_1=x_2=\hx$. 
\item[(2).] Now suppose 
\beq\label{Eq: w star gap}
w_j(\hx)<w^\star_j(\hx).
\eeq
From \cref{Eq: def concave env} we know there exists a maximizing sequence $(x_{1,n},x_{2,n})$ such that
$$
w^\star_j(\hx)=\lim_{n\to +\infty}\left[\tau_nw_j(x_{1,n}) + (1-\tau_n)\, w_{j}(x_{2,n})\right],\quad \tau_n=\frac{x_{2,n}-\hx}{x_{2,n}-x_{1,n}}.
$$
We claim that in this case it is not possible that $x_{2,n}\to +\infty$. Otherwise, consider a convergent subsequence of $x_{1,n}$ with limit $x^*\in [\ux,\hx]$. We observe $x^*<\hx$, otherwise a contradiction arises with \cref{Eq: w star gap}. Then we have $\tau_n\to 1$ and it follows from \cref{Eq: concave major} and \cref{Eq: w star to 0} that
\beq\label{Eq: x_2 finite}
w^\star_j(\hx)=\lim_{n\to +\infty}\left[\tau_nw_j(x_{1,n}) + (1-\tau_n)\, w_{j}(x_{2,n})\right]=w_j(x^*)\leq w^\star_j(x^*)<w^\star_j(\hx),
\eeq
where the last inequality holds because $w_j^\star$ is strictly increasing. The inequality \cref{Eq: x_2 finite} itself is a contradiction, hence $(x_{1,n},x_{2,n})$ is a bounded sequence and we can extract a convergent subsequence which yields $(x_1,x_2)$ for \cref{Eq: x1 x2}. 
\end{itemize}
{\it{Step 2.}} We claim that the function $w_j(\cdot)-w_j^\star(\hx)-D\varphi(\hx)(\cdot-\hx)$ attains its global maximum at $x_1$ and $x_2$ and show it in two cases.
\begin{itemize}
\item[(1).] If $w_j(\hx)=w^\star_j(\hx)$, then $x_1=x_2=\hx$ and the result follows from \cref{Eq: affine supp}. 
\item[(2).] If $w_j(\hx)<w^\star_j(\hx)$, then we know $\tau\in (0,1)$ in \cref{Eq: x1 x2}. Since $w_j^\star$ is concave and majorizes $w_j$, \cref{Eq: affine supp} yields 
$$
\begin{aligned}
w_j^\star(\hx)= {}& \tau \lc w_j^\star(\hx)+D\varphi(\hx)(x_1-\hx)\rc +(1-\tau)\lc w_j^\star(\hx)+D\varphi(\hx)(x_2-\hx)\rc              \\
\geq {}&\tau w_j^\star(x_1)
 +(1-\tau)w_j^\star(x_2)
 \geq \tau w_j(x_1)+(1-\tau)w_j(x_2)=w_j^\star(\hx).
\end{aligned}
$$
This implies that 
\beq\label{Eq: x1 x2 contacts}
w_j(x_i)=w^\star_j(x_i)=w_j^\star(\hx)+D\varphi(\hx)(x_i-\hx),\quad i\in \{1,2\}.
\eeq
From \cref{Eq: x1 x2} and the minimality of the concave envelope $w_j^\star$, we obtain 
$$
w_j^\star(z)=w_j^\star(\hx)+D\varphi(\hx)(z-\hx),\quad x_1\leq z\leq x_2.
$$
Consequently, $w_j^\star(\hx)+D\varphi(\hx)(x-\hx)\geq w_j^\star(x)\geq w_j(x)$ for all $x>\ux$ and
$$
w_j(x)-w_j^\star(\hx)-D\varphi(\hx)(x-\hx)\leq 0=w_j(x_i)-w_j^\star(\hx)-D\varphi(\hx)(x_i-\hx),\quad i\in \{1,2\}.
$$
\end{itemize}

\noindent {\it{Step 3.}} Since $(w_1,w_2)$ is a viscosity subsolution of \cref{Eq: HJB-w} on $[\ux,+\infty)$, then from \cref{def vis sol w} and {\it{Step 2}}, we infer
\beq\label{Eq: x1 x2 sub}
\begin{aligned}
&\rho\, w_j(x_1) \leq \mathcal{H}(x_1,y_j,D\varphi(\hx))\ -\ \theta\lambda_j\Big[w_j(x_1) + \Phi\big(-w_j(x_1),\,-w_{\bar\jmath}(x_1)\big)\Big],\\
&\rho\, w_j(x_2) \leq \mathcal{H}(x_2,y_j,D\varphi(\hx))\ -\ \theta\lambda_j\Big[w_j(x_2) + \Phi\big(-w_j(x_2),\,-w_{\bar\jmath}(x_2)\big)\Big],\,\, j=1,2.
\end{aligned}
\eeq
Since $w_{\bar\jmath}^\star$ is concave and majorizes $w_{\bar\jmath}$,
\beq\label{Eq: x1 x2 j2}
\begin{aligned}
w_{\bar\jmath}^\star(\hx)
\geq \tau w_{\bar\jmath}^\star(x_1)
 +(1-\tau)w_{\bar\jmath}^\star(x_2)\geq \tau w_{\bar\jmath}(x_1)
 +(1-\tau)w_{\bar\jmath}(x_2).
\end{aligned}
\eeq
Since $\Phi(z_1,z_2)$ is increasing in $z_2$, we deduce from \cref{Eq: x1 x2} and \cref{Eq: x1 x2 j2} that
\beq\label{Eq: Phi low}
-\Phi\big(-w^\star_j(\hx),\,-w^\star_{\bar\jmath}(\hx)\big)\geq -\Phi\big(-\tau w_j(x_1)-(1-\tau)w_j(x_2),\,-\tau w_{\bar\jmath}(x_1)
 -(1-\tau)w_{\bar\jmath}(x_2)\big).
\eeq
From \cref{lem:Phi-convex} and \cref{Eq: Phi low}, we obtain 
\beq\label{Eq: x1 x2 Phi}
-\theta \lambda_j\Phi\big(-w^\star_j(\hx),\,-w^\star_{\bar\jmath}(\hx)\big)\geq -\tau \theta \lambda_j\Phi\big(-w_j(x_1),\,-w_{\bar\jmath}(x_1)\big)-(1-\tau )\theta \lambda_j\Phi\big(-w_j(x_2),\,-w_{\bar\jmath}(x_2)\big).
\eeq
Therefore we deduce from \cref{Eq: x1 x2}, \cref{Eq: x1 x2 sub} and \cref{Eq: x1 x2 Phi} that 
$$
\rho w^\star_j(\hx)\leq \mathcal{H}\lc \hx,y_j,D\varphi(\hx)\rc \ -\ \theta\lambda_j\Big[w^\star_j(\hx)+ \Phi\big(-w^\star_j(\hx),\,-w^\star_{\bar\jmath}(\hx)\big)\Big],
$$ 
hence $(w_1^\star,w_2^\star)$ is a subsolution of system \cref{Eq: HJB-w}. It follows from \cref{Thm: comparison w} that $w_j^\star\leq w_j$, hence $w_j^\star= w_j$ and $w_j$ is concave. 
\end{proof}
We observe from \cref{Eq: v to w} that the mapping $w_j \mapsto v_j$ is concave and increasing, yielding the following result for the solution to the HJB system \cref{HJB}. 
\begin{corollary}\label{Prop: D2v D2w}
The function $v_j$ is concave. 
\end{corollary}

\begin{proposition}\label{Prop: C1}
We have $w_j\in C^1([\ux,+\infty))$ and $Dw_j\in BUC([\ux,+\infty))$ for $j\in \{1,2\}$.
\end{proposition}
From \cref{Prop: w concave}, $w_j$ is concave, and the proof of \cref{Prop: C1} is similar to \cite[Proposition 3.6 and Proposition 3.7]{achdou2026continuous}, hence we omit it. 
\begin{corollary}\label{cor: Dw}
For all $x\geq \ux$, $Dw_j(x)>0$. 
\end{corollary}
\begin{proof}
From coercivity in \cref{Eq: H Dw} and the boundedness of solution $(w_1,w_2)$ we know $Dw_j(x)\geq 0$. Suppose there exists $x^*>\ux$ such that $Dw_j(x^*)= 0$, it follows from \cref{Prop: w concave} that $Dw_j(x)= 0$ and $w_j(x)=w_j(x^*)$ for all $x>x^*$. We can infer from \cref{Eq: HJB-w} that $w_{\bar\jmath}(x)=w_{\bar\jmath}(x^*)$ for all $x>x^*$ and then $w_j(x)=w_{\bar\jmath}(x)=0$ for all $x>x^*$, a contradiction with \cref{Prop: barrier}.
\end{proof}
We also observe that
$Dw_j(\ux)\geq p_{\min}(\ux,y_j)$.
Indeed, if $Dw_j(\ux)<p_{\min}(\ux,y_j)$,
the affine function
\[
\varphi(x)=w_j(\ux)+p_{\min}(\ux,y_j)(x-\ux)
\]
touches $w_j$ from above at $\ux$. The viscosity
subsolution property at $\ux$ yields
\[
\rho w_j(\ux)\leq
\mathcal H(\ux,y_j,p_{\min}(\ux,y_j))
+\lambda_jR_j(\ux).
\]
On the other hand, by continuity, the HJB equation
holds at $\ux$, hence
\[
\rho w_j(\ux)=
\mathcal H(\ux,y_j,Dw_j(\ux))
+\lambda_jR_j(\ux).
\]
This contradicts the strict minimality of
$\mathcal H(\ux,y_j,\cdot)$ at $p_{\min}(\ux,y_j)$.
Consequently, \cref{Eq: c FOC} holds on
$[\ux,+\infty)$ and $s_j(\ux)\geq0$.
\begin{lemma}[Continuous dependence on the interest rate]
\label{Lemma: stability r}
Let $r_n\to r$, with $0< r_n,r\leq\rho$,
and let $w_j^{(r_n)}$ and $w_j^{(r)}$
be the corresponding solutions of the
transformed HJB system. Then, for every $L>\ux$,
\begin{equation}
Dw_j^{(r_n)}\to Dw_j^{(r)}
\quad\text{uniformly on }[\ux,L],
\qquad j=1,2.
\end{equation}
Consequently, the optimal consumption
and saving policies converge locally uniformly
as $r_n\to r$.
\end{lemma}

\begin{proof}
Since $r_n\to r>0$, the barrier estimates in \cref{Prop: barrier} provide locally uniform bounds on $w_j^{(r_n)}$, which are also locally bounded away from zero. The HJB equations and the locally uniform coercivity of the Hamiltonians yield
locally uniform bounds on $Dw_j^{(r_n)}$. The Arzelà--Ascoli theorem, the stability of constrained viscosity solutions and the comparison principle therefore imply
\beq\label{Eq: wr converg}
w_j^{(r_n)}\to w_j^{(r)}\quad\text{in }C^0_{\mathrm{loc}}([\underline x,\infty))\quad {\text{as}}\quad r_n\to r.
\eeq
By the concavity and $C^1$ regularity of
$w_j^{(r_n)}$ and $w_j^{(r)}$, the convergence
of their derivatives is locally uniform in
$(\ux,+\infty)$. It remains to consider the convergence at $\ux$. From \cref{Eq: min p}, we know
$$
p_{\min}^{(r)}(x,y_j)
=\rho\left(\frac1\psi-1\right)
(rx+y_j)^{-1/\psi}.
$$
Since $s_1^{(r_n)}(\ux)=s_1^{(r)}(\ux)=0$,
we have
$
Dw_1^{(r_n)}(\ux)
=p_{\min}^{(r_n)}(\ux,y_1)
\longrightarrow
p_{\min}^{(r)}(\ux,y_1)
=Dw_1^{(r)}(\ux).
$
For the second component, the state constraint implies
$
Dw_2^{(r_n)}(\ux)
\geq p_{\min}^{(r_n)}(\ux,y_2).
$
By the continuity of $w_2^{(r_n)}$ and $Dw_2^{(r_n)}$ at $\ux$, the HJB equation also holds
at $\ux$:
\begin{equation}
\begin{aligned}
\mathcal H^{(r_n)}
(\ux,y_2,Dw_2^{(r_n)}(\ux))=\rho w_2^{(r_n)}(\ux)-
\lambda_2 R\lc w_2^{(r_n)}(\ux),w_1^{(r_n)}(\ux)\rc.
\end{aligned}
\end{equation}
From \cref{Eq: wr converg}, 
$
\rho w_2^{(r_n)}(\ux)-
\lambda_2 R\lc w_2^{(r_n)}(\ux),w_1^{(r_n)}(\ux)\rc \to \rho w_2^{(r)}(\ux)-
\lambda_2 R\lc w_2^{(r)}(\ux),w_1^{(r)}(\ux)\rc.
$
Since $p\mapsto\mathcal H^{(r_n)}(\ux,y_2,p)$
is strictly increasing on
$[p_{\min}^{(r_n)}(\ux,y_2),+\infty)$,
and its inverse on this branch depends
continuously on $r_n$, we deduce that
$
Dw_2^{(r_n)}(\ux)\to Dw_2^{(r)}(\ux)$ as $r_n\to r$.
Thus the derivatives converge pointwise
on $[\ux,L]$. Since they are nonincreasing
in $x$ by concavity, and their limits are
continuous, the convergence is uniform
on $[\ux,L]$.

Finally, recall from \cref{Eq: c FOC} that
$$
c_j^{(r)}(x)
=\left(
\frac{\rho(1/\psi-1)}
{Dw_j^{(r)}(x)}
\right)^\psi,
\qquad
s_j^{(r)}(x)=rx+y_j-c_j^{(r)}(x).
$$
From \cref{cor: Dw} we know $Dw_j^{(r)}>0$ on $[\ux,L]$, the uniform convergence of
the derivatives implies
$$
c_j^{(r_n)}\to c_j^{(r)},
\quad
s_j^{(r_n)}\to s_j^{(r)} \quad {\text{uniformly on}}\,\, [\ux,L].
$$
\end{proof}

The next result follows from the strict convexity of the Hamiltonian and \cref{cor: Dw}, and we omit the proof. 
\begin{lemma}\label{Lemma: H convexity bound}
 For every $x^*>\underline{x}$, there exist a neighborhood $I$ of $x^*$ and constants $0<{\nu}<\aleph$ such that
\beq\label{Eq: Hpp bounds}
{\nu}\leq\mathcal H_{pp}(x,y_j,p)\leq \aleph
\eeq
for all \(x\in I\) and all \(p\) between \(Dw_j(x)\) and \(p_{\min}(x,y_j)\). Consequently,
$$
\begin{aligned}
\frac{{\nu}}{2}|Dw_j(x)-p_{\min}(x,y_j)|^2
&\leq \mathcal H(x,y_j,Dw_j(x))-\mathcal H(x,y_j,p_{\min}(x,y_j))\leq\frac{\aleph}{2}|Dw_j(x)-p_{\min}(x,y_j)|^2,
\end{aligned}
$$
and
$$
\vert \mathcal H_p(x,y_j,Dw_j(x))\vert \geq \nu|Dw_j(x)-p_{\min}(x,y_j)|.
$$
\end{lemma}

Our approach to establishing higher-order regularity of $w_j$ relies on the theory of semiconcave functions \cite{cannarsa2004semiconcave}. In view of the concavity of $w_j$ from \cref{Prop: w concave}, we establish local semiconvexity directly from the system \cref{Eq: HJB-w}.

\begin{proposition}\label{Prop: Sobolev}
The solution $w_j$ is locally semiconvex. In particular,
\beq\label{Eq: w Sobolev}
w_j\in W^{2,\infty}_{\mathrm{loc}}
((\ux,+\infty)),\qquad j=1,2.
\eeq
\end{proposition}

\begin{proof}
Fix two compact intervals
$K\Subset \operatorname{int}J
\Subset(\ux,+\infty)$. For sufficiently small $h>0$, let
\beq\label{Eq: def Delta w}
\Delta_h w_j(x)
=w_j(x+h)+w_j(x-h)-2w_j(x),
\eeq
and
\beq\label{Eq: def Delta H}
\begin{aligned}
\Delta_h\mathcal H_j(x)
:=\mathcal H(x+h,y_j,Dw_j(x+h))
+\mathcal H(x-h,y_j,Dw_j(x-h))
-2\mathcal H(x,y_j,Dw_j(x)),
\end{aligned}
\eeq
\beq\label{Eq: def Delta R}
\begin{aligned}
\Delta_hR_j(x)
:=R(w_j(x+h),w_{\bar\jmath}(x+h))+R(w_j(x-h),w_{\bar\jmath}(x-h))-2R(w_j(x),w_{\bar\jmath}(x)).
\end{aligned}
\eeq
For \cref{Eq: def Delta R} we used the notation given in \cref{Eq: Rj 2}. Taking the second order difference of the
HJB equation \cref{Eq: HJB-w} gives
\beq\label{Eq: semiconvex difference HJB}
\rho\Delta_hw_j(x)
=\Delta_h\mathcal H_j(x)+\lambda_j\Delta_hR_j(x).
\eeq
Choose a nonnegative function
$\varphi\in C_c^1(\operatorname{int}J)$
such that $\varphi=1$ on $K$, and define
\beq\label{Eq: def Mh}
M_h=
\max_{\substack{j=1,2\\x\in J}}
\left\{
-\frac{\varphi(x)\Delta_h w_j(x)}{h^2}
\right\}.
\eeq
The maximum exists because the functions in braces
are continuous on the compact interval $J$.
By concavity of $w_j$ and $\varphi\geq0$, we infer $M_h\geq 0$. Moreover, since
$\varphi\in C_c^1(\operatorname{int}J)$,
we have $\varphi=0$ in a neighborhood of
the endpoints of $J$. Hence the functions
in braces also vanish there. If $M_h=0$,
there is nothing to prove. If $M_h>0$,
any maximizing pair $(j^*,x^*)$ necessarily
satisfies $\varphi(x^*)>0$, and hence
$x^*\in\operatorname{int}J$.
From \cref{Eq: def Mh}, we have
\begin{equation}\label{Eq: semiconvex max}
\Delta_h w_{j^*}(x^*)
=-\frac{M_hh^2}{\varphi(x^*)}.
\end{equation}
Since the maximum is taken over
both components,
\begin{equation}\label{Eq: semiconvex coupling order}
\Delta_h w_{\bar\jmath^*}(x^*)
\geq\Delta_h w_{j^*}(x^*).
\end{equation}

Set
\beq
\begin{aligned}
p_\pm=Dw_{j^*}(x^*\pm h),\quad p^*=Dw_{j^*}(x^*),\quad q=p_++p_--2p^*.
\end{aligned}
\eeq
From \cref{Eq: def Delta H} and \cref{Eq: def Delta R}, we can then denote
\beq\label{Eq: def Delta H*}
\begin{aligned}
\Delta_h\mathcal H_{j^*}(x^*)
=
\mathcal H(x^*+h,y_{j^*},p_+)
+\mathcal H(x^*-h,y_{j^*},p_-)-2\mathcal H(x^*,y_{j^*},p^*),
\end{aligned}
\eeq
\beq\label{Eq: def Delta R*}
\begin{aligned}
\Delta_h R_{j^*}(x^*)=R(w_{j^*}(x^*+h),w_{\bar\jmath^*}(x^*+h))+R(w_{j^*}(x^*-h),w_{\bar\jmath^*}(x^*-h))-2R(w_{j^*}(x^*),w_{\bar\jmath^*}(x^*)).
\end{aligned}
\eeq\par
We aim to estimate \cref{Eq: def Delta H*} and \cref{Eq: def Delta R*}, which will then provide an estimate for $\Delta_h w_{j^*}(x^*)$ through \cref{Eq: semiconvex difference HJB}. For this purpose we first establish some results for $q$ and $p_--p_+$. Since $x^*$ is an interior maximum of
$-\varphi\Delta_h w_{j^*}$,
the first-order condition gives
$
\varphi'(x^*)\Delta_h w_{j^*}(x^*)
+\varphi(x^*)q=0.
$
Using \cref{Eq: semiconvex max}, we obtain
\begin{equation}\label{Eq: semiconvex q}
q=\frac{M_hh^2\varphi'(x^*)}
{\varphi(x^*)^2}.
\end{equation}

On the other hand, since $w_j$ is concave,
\[
\begin{aligned}
\Delta_h w_{j^*}(x^*)
=\int_0^h
\left[
Dw_{j^*}(x^*+t)
-Dw_{j^*}(x^*-t)
\right]dt \geq h(p_+-p_-).
\end{aligned}
\]
and consequently,
\begin{equation}\label{Eq: semiconvex gradient gap}
p_--p_+
\geq-\frac{\Delta_h w_{j^*}(x^*)}{h}
=\frac{M_hh}{\varphi(x^*)}.
\end{equation}\par
We now estimate \cref{Eq: def Delta H*}. Since $Dw_j$ is continuous and strictly positive,
all the gradients under consideration lie in a compact subset of $(0,+\infty)$. Hence,
$\mathcal H_{pp}\geq\nu>0$ on the relevant compact set, with $\nu$ independent of $h$.
$$
\begin{aligned}
&\mathcal H(x^*,y_{j^*},p_+)
+\mathcal H(x^*,y_{j^*},p_-)
-2\mathcal H(x^*,y_{j^*},p^*)\\
\geq{}&
\mathcal H_p(x^*,y_{j^*},p^*)q+\frac{\nu}{2}
\left[
(p_+-p^*)^2+(p_--p^*)^2
\right]
\geq
\frac{\nu}{4}(p_+-p_-)^2-C|q|,
\end{aligned}
$$
where we used the boundedness of
$\mathcal H_p$ on the relevant compact set.
Since $\mathcal H_x(x,y_j,p)=rp$, 
\[
\begin{aligned}
\Delta_h\mathcal H_{j^*}(x^*)
={}&\mathcal H(x^*+h,y_{j^*},p_+)
+\mathcal H(x^*-h,y_{j^*},p_-)-2\mathcal H(x^*,y_{j^*},p^*)\\
\geq{}&
\frac{\nu}{4}(p_+-p_-)^2
+rh(p_+-p_-)-C|q|
\geq
\frac{\nu}{8}(p_+-p_-)^2
-Ch^2-C|q|,
\end{aligned}
\]
where the last inequality follows from
Young's inequality.

Using \cref{Eq: semiconvex q} and
\cref{Eq: semiconvex gradient gap},
we deduce that
\begin{equation}\label{Eq: semiconvex H estimate}
\Delta_h\mathcal H_{j^*}(x^*)
\geq
\frac{\nu M_h^2h^2}
{8\varphi(x^*)^2}
-Ch^2
-C\frac{M_hh^2|\varphi'(x^*)|}
{\varphi(x^*)^2}.
\end{equation}\par
Next, we estimate \cref{Eq: def Delta R*}. Since $w_j\in C^1$, Taylor's theorem yields
\[
\begin{aligned}
\Delta_hR_{j^*}(x^*)
={}&\frac{\partial R_{j^*}}{\partial w_{j^*}}
\Delta_h w_{j^*}(x^*)+\frac{\partial R_{j^*}}{\partial w_{\bar\jmath^*}}
\Delta_h w_{\bar\jmath^*}(x^*)
+O(h^2),
\end{aligned}
\]
where the derivatives of $R_{j^*}$
are evaluated at
$(w_{j^*}(x^*),w_{\bar\jmath^*}(x^*))$.
It is easy to verify that 
$\frac{\partial R\lc w_j,w_{\bar\jmath}\rc}{\partial w_{\bar\jmath}}>0$,
then with \cref{Eq: semiconvex coupling order}, we obtain
\[
\begin{aligned}
\Delta_hR_{j^*}(x^*)
\geq
\left(
\frac{\partial R_{j^*}}{\partial w_{j^*}}
+\frac{\partial R_{j^*}}{\partial w_{\bar\jmath^*}}
\right)
\Delta_h w_{j^*}(x^*)-Ch^2\geq
-C|\Delta_h w_{j^*}(x^*)|-Ch^2.
\end{aligned}
\]
Therefore, by \cref{Eq: semiconvex max},
\begin{equation}\label{Eq: semiconvex R estimate}
\Delta_hR_{j^*}(x^*)
\geq-Ch^2\left(
1+\frac{M_h}{\varphi(x^*)}
\right).
\end{equation}

Finally, we consider \cref{Eq: semiconvex difference HJB} at $(j^*,x^*)$. Combining \cref{Eq: semiconvex max},
\cref{Eq: semiconvex H estimate}, and
\cref{Eq: semiconvex R estimate}, we get
\[
\begin{aligned}
-\frac{\rho M_hh^2}{\varphi(x^*)}
\geq
\frac{\nu M_h^2h^2}
{8\varphi(x^*)^2}-Ch^2\left(
1+\frac{M_h|\varphi'(x^*)|}
{\varphi(x^*)^2}
+\frac{M_h}{\varphi(x^*)}
\right).
\end{aligned}
\]

Since $\varphi$ and $\varphi'$ are
bounded independently of $h$, we obtain
$
{\nu}M_h^2/8\leq C(1+M_h).
$
It follows that $M_h\leq C$, with
$C$ independent of $h$. Since $\varphi=1$ on $K$, we conclude that
\[
-Ch^2\leq\Delta_hw_j(x)\leq0,
\qquad x\in K,\quad j=1,2.
\]
Thus $w_j$ is locally semiconvex. Since $w_j$ is concave, this implies the desired result \cref{Eq: w Sobolev}.
\end{proof}

We now show that the higher-income state has the higher transformed value function. 
\begin{proposition}\label{Prop: w2>w1}
Let $(w_1,w_2)$ be the unique solution of \cref{Eq: HJB-w}, then $w_2> w_1$. 
\end{proposition}
\begin{proof}
Suppose, for contradiction, that there exists $x\geq\ux$ such that $w_1(x)\geq w_2(x)$.
We know from \cref{Prop: barrier} that $w_1$ and $w_2$ converge to zero as $x\to+\infty$, hence there exists $x^*\geq\ux$ such that
\beq\label{Eq: w1-w2 delta}
\sup_{x\geq \ux}\{w_1(x)-w_2(x)\}=w_1(x^*)-w_2(x^*)=\delta\geq 0.
\eeq
\noindent {\it{Step 1}}. If $x^*>\ux$, then $Dw_1(x^*)=Dw_2(x^*)$. Moreover, $R_1(x^*)\leq 0$ and $R_2(x^*)\geq 0$ where $R_j$ is defined by \cref{Eq: Rj 2}. Subtracting the two equations in \cref{Eq: HJB-w}, we obtain that
$
\rho \delta\leq (y_1-y_2)Dw_1(x^*)
$
which yields $Dw_1(x^*)=0$ and $\delta=0$, a contradiction.\\
{\it{Step 2}}. If $x^*=\ux$ then $Dw_1(\ux)\leq Dw_2(\ux)$. We recall that ${p}_{\min}(\ux,y_1)$ and ${p}_{\min}(\ux,y_2)$ are defined in \cref{Eq: min p}. Since $y_1<y_2$, we know ${p}_{\min}(\ux,y_2)<{p}_{\min}(\ux,y_1)$. Moreover from the state constraint condition we know ${p}_{\min}(\ux,y_1)\leq Dw_1(\ux)$, hence $${p}_{\min}(\ux,y_2)<Dw_1(\ux)\leq Dw_2(\ux).$$ From the convexity of $\mathcal{H}(\ux,y_2,p)$ w.r.t $p$ we infer $\mathcal{H}(\ux,y_2,Dw_2(\ux))\geq \mathcal{H}(\ux,y_2,Dw_1(\ux))$. Since $x^*=\ux$, $w_1(\ux)-w_2(\ux)=\delta\geq 0$, we know $R_1(\ux)\leq 0$ and $R_2(\ux)\geq 0$,
$$
\begin{aligned}
\rho\, w_1(\ux)={}&\mathcal{H}(\ux,y_2,Dw_1(\ux))+ (y_1-y_2)Dw_1(\ux)+\lambda_1R_1(\ux)\\
\leq {}&\mathcal{H}(\ux,y_2,Dw_2(\ux))+\lambda_2R_2(\ux)+ (y_1-y_2)Dw_1(\ux)\\
= {}&\rho\, w_2(\ux)+(y_1-y_2)Dw_1(\ux).
\end{aligned}
$$
We then deduce $\delta=0$ and $Dw_1(\ux)=0$, a contradiction.
\end{proof}

\section{Analysis of the saving policy}
\subsection{Analysis of saving policy $s_1$}
We aim to show that $s_1(\ux)= 0$ and $s_1(x)< 0$ for all $x>\ux$. We start with an elementary inequality.
\begin{lemma}\label{Lemma: varrho a}
Let $a>1$, $0<\theta<1$ and define the functions
\beq
\varrho_1(a)=a^{1-\frac{1}{\theta}}-\theta-\lc 1-\theta\rc a^{-1/\theta},\quad \varrho_2(a)=a^{\frac{1}{\theta}-1}-\theta-\lc 1-\theta\rc a^{1/\theta}.
\eeq
Then $\varrho_1(a)<0$, $\varrho_2(a)<0$.
\end{lemma}

\begin{proposition}\label{Prop: Euler}
Let $R_j(x)$ be defined as in \cref{Eq: Rj 2}. 
\begin{itemize}
\item[(i).] For all $x^*\geq \ux$, if $s_j(x^*)\neq 0$ then
\beq\label{Eq: Dw}
(\rho-r)\,Dw_j(x^*) = s_j(x^*)\,D^2w_j(x^*)+\lambda_jDR_j(x^*).
\eeq
\item[(ii).] For all $x^*> \ux$, if $s_j(x^*)= 0$ then
\beq\label{Eq: Dw0}
(\rho-r)\,Dw_j(x^*) =\lambda_jDR_j(x^*).
\eeq
\item[(iii).] If $s_j(\ux)= 0$ then
\beq\label{Eq: Dw0 barx}
(\rho-r)\,Dw_j(\ux) \geq \lambda_jDR_j(\ux).
\eeq
\end{itemize}
\end{proposition}
\begin{proof}
For ($i$), we can differentiate the HJB equation for $w_j$, which yields \cref{Eq: Dw}.\par
For ($ii$), we observe that if $s_j(x^*)= 0$ and $x^*>\ux$ then 
$$
Dw_j(x^*)={p}_{\min}(x^*,y_j)=\frac{\rho(1-\psi)}{\psi}(rx^*+y_j)^{-1/\psi},
$$
hence for all $x\neq x^*$,
$$
\mathcal{H}(x^*,y_j,Dw_j(x))\geq \mathcal{H}(x^*,y_j,Dw_j(x^*)).
$$
Let us denote
$$
G(x):=\rho\big(w_j(x)-w_j(x^*)\big)-r(x-x^*)Dw_j(x)-\lambda_j\big(R_j(x)-R_j(x^*)\big),
$$
Since $\mathcal{H}(x,y_j,Dw_j(x))=r(x-x^*)Dw_j(x)+\mathcal{H}(x^*,y_j,Dw_j(x))$, \cref{Eq: HJB-w} implies that 
\beq\label{Eq: G geq 0}
\begin{aligned}
G(x)=\mathcal H(x^*,y_j,Dw_j(x))-\mathcal H(x^*,y_j,Dw_j(x^*))\geq 0.
\end{aligned}
\eeq
Since $G(x^*)= 0$,
$$
\begin{aligned}
\lim_{x\to x^*}\frac{G(x)-G(x^*)}{x-x^*}={}&\lim_{x\to x^*}\frac{\rho\big(w_j(x)-w_j(x^*)\big)}{x-x^*}-r\lim_{x\to x^*}Dw_j(x)-\lim_{x\to x^*}\frac{\lambda_j\big(R_j(x)-R_j(x^*)\big)}{x-x^*}\\
={}&(\rho-r)\,Dw_j(x^*) -\lambda_jDR_j(x^*).
\end{aligned}
$$
therefore $G(x)$ is differentiable at $x^*$. We observe from \cref{Eq: G geq 0} that $x^*>\ux$ is a local minimum of $G(x)$, hence $DG(x^*)= 0$, which yields \cref{Eq: Dw0}. \par
For ($iii$), we observe the proof is similar to ($ii$). We denote 
$$
G(x):=\rho\big(w_j(x)-w_j(\ux)\big)-r(x-\ux)Dw_j(x)-\lambda_j\big(R_j(x)-R_j(\ux)\big),
$$
it follows $G(x)\geq 0$ and $G(\ux)=0$, hence $DG(\ux)\geq 0$, which yields \cref{Eq: Dw0 barx}. 
\end{proof}
Let us denote 
\beq\label{Eq: def a}
a(x)=\frac{w_1(x)}{w_2(x)}>1.
\eeq
We recall \cref{Eq: Rj 2} and a direct computation with chain rule yields 
\begin{align}
DR_1(x) &= a(x)^{1-1/\theta}\,Dw_2(x) \ -\ \left[\theta+\Big(1-\theta\Big)a(x)^{-1/\theta}\right]Dw_1(x), \label{Eq: DR1}\\
DR_2(x) &= a(x)^{1/\theta-1}\,Dw_1(x) \ +\ \left[\Big(\theta-1\Big)a(x)^{1/\theta}-\theta\right]Dw_2(x).\label{Eq: DR2}
\end{align}
\begin{lemma}\label{Lemma: Dw ineq}
If $x>\ux$ and $Dw_2(x)\leq Dw_1(x)$, then $s_1(x)< 0$. If $Dw_2(\ux)\leq Dw_1(\ux)$ then $s_1(\ux)=0$. 
\end{lemma}
\begin{proof}
We first consider the case $x>\ux$. From $Dw_2(x)\leq Dw_1(x)$ and \cref{Eq: DR1} we deduce 
$$
DR_1(x) \leq \lc \,a(x)^{1-1/\theta}-\left[\theta+\Big(1-\theta\Big)a(x)^{-1/\theta}\right] \rc Dw_1(x).
$$
\cref{Lemma: varrho a} yields that $DR_1(x) <0$. We argue by contradiction and suppose $s_1(x)\geq 0$. \par
 If $s_1(x)>0$, then with \cref{Prop: w concave} we infer $ s_1(x)\,D^2w_1(x)\leq 0$. From \cref{Prop: Euler}, we obtain  $(\rho-r)\,Dw_1(x)<0$, a contradiction. \par
 If $s_1(x)=0$, we can use \cref{Eq: Dw0} in \cref{Prop: Euler} and again obtain the desired contradiction.\par
For the case $x=\ux$, an analogous argument as above leads to a contradiction.
\end{proof}
\begin{theorem}\label{Thm: s1 leq 0}
There holds $s_1(\ux)=0$ and $s_1(x)< 0$ for all $x> \ux$. 
\end{theorem}
\begin{proof}
{\it{Step 1.}} We first show that $s_1(x)\leq 0$ for all $x\geq \ux$. Suppose there exists $x^*$ such that $s_1(x^*)>0$, then from \cref{Lemma: Dw ineq} we know $Dw_2(x^*)>Dw_1(x^*)$. It follows from \cref{Eq: c FOC} that $c_2(x^*)<c_1(x^*)$. Since $y_2>y_1$, $s_2(x^*)>s_1(x^*)>0$. We can then deduce from \cref{Prop: Euler} that
$$
(\rho-r)\,Dw_2(x^*) = s_2(x^*)\,D^2w_2(x^*)+\lambda_2DR_2(x^*).
$$
From \cref{Prop: w concave} and $s_2(x^*)>0$ we have $ s_2(x^*)\,D^2w_2(x^*)\leq 0$. Also, from \cref{Prop: w2>w1}, $0>w_2(x^*)>w_1(x^*)$. Let us denote 
$$
a(x^*):=\frac{w_1(x^*)}{w_2(x^*)}>1.
$$
From \cref{Lemma: varrho a}, we know $\varrho_2(a(x^*))<0$. From $Dw_2(x^*)>Dw_1(x^*)$ we deduce 
$$
DR_2(x^*)<\varrho_2(a(x^*))Dw_2(x^*)<0.
$$
We then obtain $(\rho-r)\,Dw_2(x^*)<0$, a contradiction. \\
{\it{Step 2.}} We now prove by contradiction that $s_1(x)< 0$ for all $x>\ux$. Suppose there exists $x^*>\ux$ such that $s_1(x^*)=0$, then from \cref{Lemma: Dw ineq} $Dw_2(x^*)>Dw_1(x^*)$. The rest of the proof is similar to {\it{Step 1}}, hence we omit it. 
\end{proof}

\begin{corollary}
We have
$
w_1\in C^2((\ux,+\infty)).
$
\end{corollary}

\begin{proof}
From \cref{Eq: HJB-w} we know
\[
\mathcal H(x,y_1,Dw_1(x))
=(\rho+\theta\lambda_1)w_1+\theta\lambda_1(-w_1)^{1-1/\theta}(-w_2)^{1/\theta}.
\]
From $w_1,w_2\in C^1((\ux,+\infty))$ and $
\mathcal H_p(x,y_1,Dw_1(x))
=s_1(x)<0
$
for $x>\ux$,
the implicit function theorem implies that
$Dw_1\in C^1((\ux,+\infty))$.
\end{proof}

\subsection{Analysis of saving policy $s_2(x)$}

For the analysis of $s_2$, we will need the following result. 
\begin{lemma}\label{Lemma varrho b}
For any $z>1$, we define the following function 
$$
\varrho_z(a):=\frac1\theta\,a^{1/\theta-1}\,z +\ \left[\Big(1-\frac1\theta\Big)a^{1/\theta}-1\right].
$$
Then 
\beq\label{Eq: varrho b sup}
\sup_{a\in (1,+\infty)}\varrho_z(a)=z^{1/\theta}-1,
\eeq
and for any $z'\in (1,z]$, 
\beq\label{Eq: varrho b inf}
\inf_{a\in [1,z']}\varrho_z(a)=\frac{z-1}{\theta}.
\eeq
\end{lemma}
\begin{lemma}\label{Lemma: s2 leq 0}
For $x>\ux$, if $Dw_1(x)\leq Dw_2(x)$ then $s_2(x)< 0$. If $Dw_1(\ux)\leq Dw_2(\ux)$, then $s_2(\ux)=0$.
\end{lemma}
\begin{proof}
{\it{Part 1.}} Suppose there exists $x^*> \ux$ such that $Dw_1(x^*)\leq Dw_2(x^*)$ and $s_2(x^*)\geq 0$. \Cref{Lemma: varrho a} yields $DR_2(x^*)\leq \varrho_2(a(x^*))Dw_2(x^*)<0$. From \cref{Prop: Euler}, we then infer 
$$
0\leq (\rho-r)\,Dw_2(x^*) \leq \lambda_2DR_2(x^*)<0,
$$
a contradiction. \par
{\it{Part 2.}} From the state constraint condition we know $s_2(\ux)\geq 0$. Now suppose $Dw_1(\ux)\leq Dw_2(\ux)$ and $s_2(\ux)> 0$, \cref{Prop: Euler} again yields 
$
0\leq (\rho-r)\,Dw_2(\ux) \leq \lambda_2DR_2(\ux)<0,
$
a contradiction. 
\end{proof}
\begin{lemma}\label{Lemma: Dw1 Dw2}
There holds $Dw_1(\ux)> Dw_2(\ux)$. 
\end{lemma}
\begin{proof}
Suppose, to the contrary that $Dw_1(\ux)\leq Dw_2(\ux)$, then \cref{Lemma: s2 leq 0} yields $s_2(\ux)=0$. We know from \cref{Thm: s1 leq 0} that $s_1(\ux)=0$, hence 
$$
Dw_2(\ux)=\frac{\rho(1-\psi)}{\psi}(r\ux+y_2)^{-1/\psi}<\frac{\rho(1-\psi)}{\psi}(r\ux+y_1)^{-1/\psi}=Dw_1(\ux),
$$
a contradiction with $Dw_1(\ux)\leq Dw_2(\ux)$.
\end{proof}
\begin{proposition}\label{Prop:s2 barx}
Suppose $\rho>r$, then $s_2(x)<0$ for all sufficiently large $x$. Moreover, if $s_2(\ux)>0$, then there exists $\bar{x}>\ux$ such that $s_2(\bar{x})=0$ and $s_2(x)<0$ for all $x>\bar{x}$.
\end{proposition}
\begin{proof}
We consider $x^*>\ux$ such that $s_2(x^*)\geq 0$. From \cref{Lemma: s2 leq 0} we know this implies $Dw_1(x^*)> Dw_2(x^*)$.
From \cref{Prop: Euler} and \cref{Eq: DR2} we infer, by denoting $a(x)=\frac{w_1(x)}{w_2(x)}$,
\beq\label{Eq: Dw2}
\rho-r\leq  \theta \lambda_2\lc \frac1\theta\,a(x^*)^{1/\theta-1}\,\frac{Dw_1(x^*)}{Dw_2(x^*)} \ +\ \left[\Big(1-\frac1\theta\Big)a(x^*)^{1/\theta}-1\right]\rc.
\eeq
From \cref{Thm: s1 leq 0}, we know $c_1(x^*)> rx^*+y_1$. From $c_2(x^*)\leq rx^*+y_2$, we deduce with \cref{Eq: c FOC} that 
$$
0<\frac{Dw_1(x^*)}{Dw_2(x^*)}< \lc \frac{rx^*+y_2}{rx^*+y_1}\rc^{1/\psi}.
$$
We infer from \cref{Lemma varrho b} that
$$
0<\rho-r\leq  \theta \lambda_2\left[\lc\frac{Dw_1(x^*)}{Dw_2(x^*)}\rc^{1/\theta}-1\right]<\theta  \lambda_2\left[\lc \frac{rx^*+y_2}{rx^*+y_1}\rc^{\frac{1}{\theta\psi}}-1\right].
$$
This cannot occur for sufficiently large $x^*$ since
$$
\lim_{x\to +\infty}\lc\frac{rx+y_2}{rx+y_1}\rc^{\frac{1}{\theta\psi}}-1=0.
$$
Finally we deduce the existence of such $\bar{x}$ from the continuity of $s_2$. 
\end{proof}

We now establish a sufficient condition ensuring that $s_2(\ux)=0$. This will be used to prove the existence of stationary equilibria in the Aiyagari and Huggett models, by showing that the stationary wealth distribution collapses to a Dirac mass at $\ux$
when $r$ is sufficiently small. The main difficulty is the presence of $a(x)$ in \cref{Eq: Dw2}. We cannot use the sub- and supersolution ratio as an upper bound for $a(x)$ since $b/r$ blows up as $r\to 0$. 

\begin{proposition}\label{Prop: s2 leq 0}
Suppose 
\beq\label{Eq: condition s2=0}
\rho-r\geq \theta \lambda_2\left[\lc \frac{r\ux+y_2}{r\ux+y_1}\rc^{\frac{1}{\theta \p}}-1\right].
\eeq
then $s_2<0$ for all $x> \ux$ and $s_2(\ux)=0$. 
\end{proposition}
\begin{proof}
Let us suppose, anticipating a contradiction, that there exists a $x^*>\ux$ such that $s_2(x^*)\geq 0$. We deduce from \cref{Prop: Euler} again \cref{Eq: Dw2}. From \cref{Lemma: s2 leq 0}, $Dw_1(x^*)> Dw_2(x^*)$ and
\beq\label{Eq: Dw ratio s2}
1<\frac{Dw_1(x^*)}{Dw_2(x^*)}<\lc \frac{rx^*+y_2}{rx^*+y_1}\rc^{1/\psi}< \lc \frac{r\ux+y_2}{r\ux+y_1}\rc^{1/\psi}.
\eeq
Since $a(x^*)>1$, we obtain by first using \cref{Eq: varrho b sup} in \cref{Lemma varrho b} and then \cref{Eq: Dw ratio s2} that  
$$
\frac1\theta\,a(x^*)^{1/\theta-1}\,\frac{Dw_1(x^*)}{Dw_2(x^*)} \ +\ \left[\Big(1-\frac1\theta\Big)a(x^*)^{1/\theta}-1\right]\leq \lc \frac{Dw_1(x^*)}{Dw_2(x^*)} \rc^{1/\theta}-1\leq \lc \frac{r\ux+y_2}{r\ux+y_1}\rc^{\frac{1}{\theta \p}}-1. 
$$
With \cref{Eq: Dw2}, we obtain 
$$
\rho-r< \theta \lambda_2\left[\lc \frac{r\ux+y_2}{r\ux+y_1}\rc^{\frac{1}{\theta \p}}-1\right],
$$
contradicting \cref{Eq: condition s2=0}. Therefore $s_2<0$ for all $x> \ux$. It follows from the state constraint condition and continuity of $s_2$ that $s_2(\ux)=0$. 
\end{proof}

\begin{proposition}\label{Prop: s2boundary 2}
Suppose $0< r\leq \rho$ and 
\beq\label{Eq: condition s2ux>0}
\begin{aligned}
\lc \rho-r\rc(r\ux+y_2)^{-\frac{1}{\psi}}+\lambda_2\lc \underbrace{(r\ux+y_2)^{-\frac{1}{\psi}}-(r\ux+y_1)^{-\frac{1}{\psi}}}_{<0}\rc< 0.
\end{aligned}
\eeq
Then $s_2(\ux)>0$. 
\end{proposition}
\begin{proof}
Suppose, for a contradiction, that $s_2(\ux)=0$, then 
$$
Dw_2(\ux)=\frac{\rho(1-\psi)}{\psi}(r\ux +y_2)^{-1/\psi},\quad Dw_1(\ux)=\frac{\rho(1-\psi)}{\psi}(r\ux+y_1)^{-1/\psi}.
$$
We deduce from \cref{Eq: Dw0 barx} in \cref{Prop: Euler} that 
\beq\label{Eq: rho-r 2}
\rho-r\geq \frac{\lambda_2DR_2(\ux)}{Dw_2(\ux) }=\lambda_2\lc \,a(\ux)^{1/\theta-1}\,\frac{Dw_1(\ux)}{Dw_2(\ux)} \ +\ \left[\Big(\theta-1\Big)a(\ux)^{1/\theta}-\theta\right]\rc.
\eeq
We consider a lower bound for the right hand side of \cref{Eq: rho-r 2}. We know from \cref{Eq: Rj} and \cref{Prop: w2>w1} that $R_1(\ux)> 0$ and $R_2(\ux)< 0$. From $s_2(\ux)=s_1(\ux)=0$ and the continuity of $Dw_j$ at $\ux$, we obtain from \cref{Eq: HJB-w} that
$$
\begin{aligned}
&w_2(\ux)= -(r\ux+y_2)^{1-\psi^{-1}}+\frac{\lambda_2}{\rho}R_2(\ux)< -(r\ux+y_2)^{1-\psi^{-1}},\\
&w_1(\ux)= -(r\ux+y_1)^{1-\psi^{-1}}+\frac{\lambda_1}{\rho}R_1(\ux)> -(r\ux+y_1)^{1-\psi^{-1}}.
\end{aligned}
$$
We then infer that 
$$
1< a(\ux)< \lc\frac{r\ux+y_1}{r\ux+y_2}\rc^{1-\psi^{-1}}< \lc \frac{r\ux+y_1}{r\ux+y_2}\rc^{-1/\psi}=\frac{Dw_1(\ux)}{Dw_2(\ux)}.
$$
Therefore we use \cref{Eq: varrho b inf} in \cref{Lemma varrho b} to obtain
$$
a(\ux)^{1/\theta-1}\,\frac{Dw_1(\ux)}{Dw_2(\ux)} \ +\ \left[\Big(\theta-1\Big)a(\ux)^{1/\theta}-\theta\right]\geq \frac{Dw_1(\ux)}{Dw_2(\ux)}-1=\lc \frac{r\ux+y_1}{r\ux+y_2}\rc^{-1/\psi}-1,
$$
hence 
$$
\rho-r\geq \lambda_2\lc \frac{r\ux+y_1}{r\ux+y_2}\rc^{-1/\psi}-\lambda_2,
$$
a contradiction with \cref{Eq: condition s2ux>0}.
\end{proof}

\begin{proposition}
There holds $\lim_{x\to \ux}D^2w_1(x)=-\infty$. 
\end{proposition}
\begin{proof}
From \cref{Lemma: Dw1 Dw2} we know $Dw_1(\ux)>Dw_2(\ux)$. We can infer from \cref{Eq: DR1} and \cref{Lemma: varrho a} that 
$$
DR_1(\ux)<\varrho_1(a(\ux))Dw_1(\ux)<0,\quad {\text{where}}\,\,a(\ux)=\frac{w_1(\ux)}{w_2(\ux)}>1.
$$
Suppose $\lim_{x\to \ux}D^2w_1(x)=-\infty$ does not hold, then there exists a sequence $x_n\downarrow \ux$ such that $D^2w_1(x_n)$ remains bounded from below. Moreover, we know $s_1(x_n)<0$ and $D^2w_1(x_n)\leq 0$. By passing to the limit and using $s_1(\ux)=0$, we deduce 
$$
\lim_{x_n\downarrow \ux}s_1(x_n)D^2w_1(x_n)=0,\quad 0\leq (\rho-r)Dw_1(\ux)=\lambda_1DR_1(\ux)<0,
$$
a contradiction. 
\end{proof}

\section{Analysis of the system of Fokker--Planck--Kolmogorov equations}
We consider the FPK system
\begin{equation}\label{Eq: FP m}
		- \frac{\partial}{\partial x} \left[ (rx + y_j - c_j(x)) m_j(x) \right]+\lambda_{\bar \jmath}m_{\bar \jmath}(x) -\lambda_jm_j(x)=0.
\end{equation}
The weak formulation introduced below is valid for all $0<r\leq\rho$. We establish the existence, uniqueness and characterize the structure of weak solutions in the regime $r<\rho$, while the case $r=\rho$ will be addressed in the next section.
\begin{definition}\label{Def: FPK sol weak}
The nonnegative finite Borel measure $m$ with $m=\sum_{j\in \{1,2\}}m_j\otimes\delta_{y_j}(y)$ is a weak solution to \cref{Eq: FP m} if 
\beq\label{Eq: FPK mass one}
m_1([\underline{x},+\infty))+m_2([\underline{x},+\infty))=1,
\eeq
and for all test functions $(\phi_1,\phi_2)\in \left(C_c^1([\ux,+\infty))\right)^2$ and $j\in \{1,2\}$,
\begin{equation}\label{Eq: weak FPK}
\int_{x\geq \ux}\lambda_j \phi_j(x)dm_j-\int_{x\geq \ux}\lambda_{\bar \jmath}\phi_j(x)dm_{\bar \jmath}=\int_{x\geq \ux}s_j(x)D\phi_j(x)dm_j.
\end{equation}
\end{definition}

\begin{lemma}[Zero-flux identity]
\label{Lemma: zero flux}
Let $(m_1,m_2)$ be a weak solution to the FPK system \cref{Eq: FP m} in the sense of
\cref{Def: FPK sol weak}. Then
\begin{equation}\label{Eq: zero flux}
s_1m_1+s_2m_2=0
\end{equation}
in the sense of measures on $[\ux,+\infty)$.
\end{lemma}

\begin{proof}
Taking $\phi_1=\phi_2=\phi$ in
\cref{Eq: weak FPK} and adding the two equations,
we obtain
\[
\int_{x\geq\ux}D\phi\,d(s_1m_1+s_2m_2)=0
\]
for all $\phi\in C_c^1([\ux,+\infty))$.
Since every function in $C_c([\ux,+\infty))$
is the derivative of a function in
$C_c^1([\ux,+\infty))$, we obtain
\cref{Eq: zero flux}.
\end{proof}

\begin{lemma}[Absence of interior atoms]
\label{Lemma: no interior atoms}
If $(m_1,m_2)$ is a stationary weak solution
of the FPK system consisting of nonnegative finite Borel measures, then
\begin{equation}
m_j(\{x\})=0,\qquad
x>\underline{x},\quad j=1,2.
\end{equation}
\end{lemma}

\begin{proof}
Fix $x^*>\underline{x}$. Choose
$\chi\in C_c^1((-1,1))$ such that
$0\leq\chi\leq1$ and $\chi=1$ in a
neighborhood of $0$. We distinguish two cases.

\medskip
\noindent
\textit{Case 1: $s_2(x^*)\neq0$.}
For sufficiently small $\varepsilon>0$,
consider the test function
$$
\phi_\varepsilon(x)
=(x-x^*)\chi\left(
\frac{x-x^*}{\varepsilon}\right).
$$
It satisfies
$$
\phi_\varepsilon(x^*)=0,\quad
D\phi_\varepsilon(x^*)=1,\quad
\|\phi_\varepsilon\|_\infty
\leq C\varepsilon,\quad
\|D\phi_\varepsilon\|_\infty\leq C.
$$
Using $\phi_\varepsilon$ in
\cref{Eq: weak FPK}, we obtain
\begin{equation}
\begin{aligned}
\lambda_j\int_{x\geq \ux}\phi_\varepsilon\,dm_j
-\lambda_{\bar\jmath}
\int_{x\geq \ux}\phi_\varepsilon\,dm_{\bar\jmath}=
\int_{x\geq \ux} s_j(x)D\phi_\varepsilon(x)\,dm_j,
\qquad j=1,2.
\end{aligned}
\end{equation}
Since $m_1,m_2$ are finite measures,
the left-hand side tends to zero as
$\varepsilon\to0$. On the other hand, by continuity of
$s_j$, the uniform boundedness of
$D\phi_\varepsilon$, and the dominated
convergence theorem, the right-hand
side converges to $s_j(x^*)m_j(\{x^*\})$. Consequently,
$$
s_j(x^*)m_j(\{x^*\})=0,
\qquad j=1,2.
$$
Since $s_j(x^*)\neq 0$, we conclude that
$
m_1(\{x^*\})=m_2(\{x^*\})=0.
$

\medskip
\noindent
\textit{Case 2: $s_2(x^*)=0$.}
Since $s_1(x^*)<0$, the argument in \textit{Case 1} again gives
$
m_1(\{x^*\})=0.
$
To prove that $m_2(\{x^*\})=0$,
consider the test function
$$
\psi_\varepsilon(x)
=\chi\left(
\frac{x-x^*}{\varepsilon}\right),\quad D\psi_\varepsilon(x)
=\frac1{\varepsilon}
\chi'\left(
\frac{x-x^*}{\varepsilon}\right).
$$
Using the second equation in
\cref{Eq: weak FPK}, we obtain
\begin{equation}
\begin{aligned}
\lambda_2\int_{x\geq \ux}\psi_\varepsilon\,dm_2
-\lambda_1\int_{x\geq \ux}\psi_\varepsilon\,dm_1=
\int_{x\geq \ux} s_2(x)D\psi_\varepsilon(x)\,dm_2(x).
\end{aligned}
\label{Eq: FPK no atoms zero}
\end{equation}

Since $\psi_\varepsilon$ is uniformly
bounded and converges pointwise to
the indicator function of $\{x^*\}$,
$$
\lim_{\varepsilon \to 0}\lc\lambda_2\int_{x\geq \ux}\psi_\varepsilon\,dm_2
-\lambda_1\int_{x\geq \ux}\psi_\varepsilon\,dm_1\rc
=
\lambda_2m_2(\{x^*\})
-\lambda_1m_1(\{x^*\})
=\lambda_2m_2(\{x^*\}).
$$

By the local Lipschitz continuity
of $s_2$ and $s_2(x^*)=0$,
there exists $L>0$ such that
$$
|s_2(x)|\leq L|x-x^*|
$$
for $x$ sufficiently close to $x^*$. Since $\chi$ is constant near zero
and supported in $(-1,1)$,
we obtain
\begin{equation}
\begin{aligned}
\left|
\int_{x\geq \ux} s_2(x)D\psi_\varepsilon(x)
\,dm_2\right|\leq
L\|\chi'\|_\infty\,
m_2\left(
\{x:0<|x-x^*|\leq\varepsilon\}
\right).
\end{aligned}
\end{equation}
Moreover, $s_2(x)D\psi_\varepsilon(x)$ converges pointwise to $0$ as $\varepsilon \to 0$. Since $m_2$ is a finite measure, by the dominated convergence theorem the right-hand side of \cref{Eq: FPK no atoms zero} tends to zero
as $\varepsilon\to 0$. Passing to the limit in
\cref{Eq: FPK no atoms zero}
yields
$
m_2(\{x^*\})=0.
$
Since $x^*>\underline{x}$ was arbitrary, the proof is complete.
\end{proof}

Suppose that $0<r<\rho$ and $s_2(\ux)>0$. From \Cref{Prop:s2 barx} and the continuity of $s_2$, we know that there exists $\widehat{x}$
\beq\label{Eq: def hx}
\widehat{x}=\min\{x>\ux:\,\, s_2(x)=0\}.
\eeq

\begin{proposition}[Support of solutions]
\label{Prop: s2 hatx}
Suppose that $0<r<\rho$ and $s_2(\ux)>0$, and let $\widehat{x}$ be defined by \cref{Eq: def hx}.
Then every weak solution $(m_1,m_2)$ of
\cref{Eq: weak FPK} satisfies
\begin{equation}\label{Eq: support FPK early}
m_j([\widehat{x},+\infty))=0,
\qquad j=1,2.
\end{equation}
\end{proposition}
The proof of \cref{Prop: s2 hatx} above is similar to \cite[Proposition 4.2]{achdou2026continuous} and \cref{Prop: FPK degenerate} below, hence we skip it. 

\begin{proposition}[Structure of weak solutions to the FPK system]
\label{Prop: FPK}
Suppose that $0<r<\rho$ and $s_2(\ux)>0$, and let $\widehat{x}$ be defined by \cref{Eq: def hx}.
Define, for $\ux<x<\widehat{x}$,
\begin{equation}\label{Eq: FPK integrating factor}
 E(x)=\exp\left(\int_{\ux}^x
 \left[-\frac{\lambda_1}{s_1(z)}
 -\frac{\lambda_2}{s_2(z)}\right]dz\right).
\end{equation}
Then $E(\ux+)=1$ and $E(\widehat{x}-)=0$.
For every weak solution $(m_1,m_2)$, there exists a positive real number $\kappa_2>0$ such that
\begin{equation}\label{Eq: def m}
\begin{aligned}
 dm_1(x)=g_1(x)\,dx+\mu_1\delta_{\ux}(dx),\quad 
 dm_2(x)=g_2(x)\,dx,
\end{aligned}
\end{equation}
where the densities $g_1$ and $g_2$ vanish outside $(\ux,\widehat{x})$ and
\begin{equation}\label{Eq: g2}
 g_2(x)=\frac{\kappa_2}{s_2(x)}E(x),
 \qquad \ux<x<\widehat{x},
\end{equation}
\begin{equation}\label{Eq: g1}
 g_1(x)=-\frac{\kappa_2}{s_1(x)}E(x),
 \qquad \ux<x<\widehat{x}.
\end{equation}
The boundary masses satisfy
\begin{equation}\label{Eq: boundary flux}
 \mu_1=\frac{\kappa_2}{\lambda_1},\qquad \mu_2=0.
\end{equation}
\end{proposition}
\begin{proof}
From \cref{Lemma: zero flux} and the fact that
$s_1<0<s_2$ in $(\ux,\widehat{x})$, we may define
the nonnegative Radon measure
\[
F=s_2m_2=-s_1m_1.
\]
From the FPK equation \cref{Eq: FP m} with $j=2$,
we deduce that
\begin{equation}\label{Eq: sg}
DF=\left(-\frac{\lambda_1}{s_1(x)}
-\frac{\lambda_2}{s_2(x)}\right)F
\quad\text{on }(\ux,\widehat{x})
\end{equation}
in the sense of distributions. We now aim at justifying that \cref{Eq: FPK integrating factor} is meaningful.
From the asymptotic expansion \cref{Eq: expansion s1}, we know $1/(-s_1)$ is integrable near $\ux$. Since
$s_2(\ux)>0$ and $s_2$ is continuous, $1/s_2$ is
integrable there as well. Thus the integral in
\cref{Eq: FPK integrating factor} is well defined,
$E(\ux+)=1$, and $E$ is positive on $(\ux,\widehat{x})$.

Multiplying \cref{Eq: sg} by the integrating factor $E^{-1}$
gives $D(E^{-1}F)=0$ in the sense of distributions. Therefore
\beq\label{Eq: F kappa}
E^{-1}F=\kappa_2\,dx,\quad \kappa_2\geq0.
\eeq
Indeed, a Radon measure with vanishing distributional derivative
on an interval is a constant multiple of Lebesgue measure.
This proves \cref{Eq: g2}--\cref{Eq: g1} and, in particular,
absolute continuity of $m_j$ with respect to Lebesgue measure in $(\ux,+\infty)$.

We now examine the right endpoint. Since $s_1(\widehat{x})<0$
and $s_2(\widehat{x})=0$, local Lipschitz continuity of $s_2$
implies that, for some $L>0$,
$$
 0<s_2(x)\leq L(\widehat{x}-x)
 \qquad\text{for }x<\widehat{x}\text{ near }\widehat{x}.
$$
Consequently,
$$
 \int_{\xi}^{\widehat{x}}\frac{dz}{s_2(z)}=+\infty
 \qquad(\ux<\xi<\widehat{x}),
$$
whereas $1/s_1$ stays bounded near $\widehat{x}$.
It follows that $E(x)\to0$ as $x\uparrow\widehat{x}$.
In particular, $E$ is bounded on $(\ux,\widehat{x})$.

The densities are integrable. Near $\ux$ this follows directly
from $E(\ux+)=1$, the asymptotic expansion \cref{Eq: expansion s1} for $s_1$ near $\ux$,
and $s_2(\ux)>0$. Near $\widehat{x}$, $E/(-s_1)$
is integrable because $E$ is bounded and $s_1<0$. To deal with $E/s_2$, use
\begin{equation}\label{Eq: FPK integrating factor derivative}
 E'(x)=\lambda_1\frac{E(x)}{-s_1(x)}
 -\lambda_2\frac{E(x)}{s_2(x)}.
\end{equation}
Integrating this identity from $\xi$ to $z<\widehat{x}$ gives
\begin{equation}
 \lambda_2\int_{\xi}^{z}\frac{E(x)}{s_2(x)}\,dx
 =\lambda_1\int_{\xi}^{z}\frac{E(x)}{-s_1(x)}\,dx
 +E(\xi)-E(z),
\end{equation}
whose right-hand side remains bounded as $z\uparrow\widehat{x}$.
Thus $g_1,g_2\in L^1((\ux,\widehat{x}))$.

Next, set $\mu_j=m_j(\{\ux\})$. From $s_2(\ux)>0$, we deduce $\mu_2=0$. We infer from \cref{Eq: F kappa} that $s_2g_2=\kappa_2E$, hence
$$
 \lim_{x\downarrow\ux}s_2(x)g_2(x)=\kappa_2,
 \qquad
 \lim_{x\uparrow\widehat{x}}s_2(x)g_2(x)=0.
$$
Integration by parts in \cref{Eq: weak FPK} with $j=2$, for arbitrary $\phi\in C_c^1([\ux,+\infty))$, gives
$$
 \begin{aligned}
-\lambda_1\mu_1\phi(\ux)
 -\int_{\ux}^{\widehat{x}}\kappa_2E'(x)\phi(x)\,dx=-\kappa_2\phi(\ux)
 -\int_{\ux}^{\widehat{x}}\kappa_2E'(x)\phi(x)\,dx.
 \end{aligned}
$$
Therefore $\lambda_1\mu_1=\kappa_2$, which gives
\cref{Eq: boundary flux}. If $\kappa_2=0$, then both densities
and both boundary masses vanish, contradicting total mass one \cref{Eq: FPK mass one}.
Therefore we conclude $\kappa_2>0$.
\end{proof}


\begin{proposition}
\label{Prop: FPK degenerate}
Suppose $s_2(\ux)=0$. Then the stationary
FPK equation \cref{Eq: weak FPK} admits
exactly one weak solution, given by
\begin{equation}\label{Eq: FPK boundary solution}
m_1=\frac{\lambda_2}{\lambda_1+\lambda_2}
\delta_{\ux},
\qquad
m_2=\frac{\lambda_1}{\lambda_1+\lambda_2}
\delta_{\ux}.
\end{equation}
\end{proposition}

\begin{proof}
Since $s_1(\ux)=s_2(\ux)=0$, the measures
in \cref{Eq: FPK boundary solution}
satisfy \cref{Eq: weak FPK}. We prove
uniqueness. From \cref{Lemma: zero flux} and $s_1<0$ on $(\ux,+\infty)$, we have
$$
s_2m_2=-s_1m_1\geq0
\quad\text{on }(\ux,+\infty).
$$
Suppose that $s_2>0$ somewhere in $(\ux,+\infty)$, and let $I=(z,z')$ be any connected component of
$\{x>\ux:s_2(x)>0\}$. Then $z\geq\ux$ and $s_2(z)=0$. As in the proof of \cref{Prop: FPK},
the invariant measures have densities
on $I$, satisfying
$$
g_2(x)=\frac{\kappa_2}{s_2(x)}
\exp\left(
\int_{\xi}^x
\left[-\frac{\lambda_1}{s_1(z)}
-\frac{\lambda_2}{s_2(z)}\right]dz
\right),
$$
where $\xi\in I$ and $\kappa_2=s_2(\xi)g_2(\xi) \geq0$.

Since $w_2$ is concave, $c_2$ is
nondecreasing. Consequently, using $s_2(z)=0$, we obtain
\beq\label{Eq: s2 upper bound}
\begin{aligned}
s_2(x)=rx+y_2-c_2(x)\leq r(x-z),
\quad z<x<z'.
\end{aligned}
\eeq
Moreover, $1/(-s_1)$ is integrable near $z$. Indeed, if $z>\ux$ this follows from $s_1(z)<0$, while if
$z=\ux$ it follows from the expansion \cref{Eq: expansion s1}. Therefore,
$$
\begin{aligned}
\exp\left(
\int_{\xi}^x
\left[-\frac{\lambda_1}{s_1(z)}
-\frac{\lambda_2}{s_2(z)}\right]dz
\right)=
\exp\left(
-\lambda_1\int_x^{\xi}\frac{dz}{-s_1(z)}
+\lambda_2\int_x^{\xi}\frac{dz}{s_2(z)}
\right)
\geq C>0
\end{aligned}
$$
for $z<x<\xi$, where $C$ is independent of $x$. Consequently, if $\kappa_2>0$, then \cref{Eq: s2 upper bound}
 implies that $g_2$ is not integrable near $z$, contradicting the finiteness of $m_2$. Hence $\kappa_2=0$, and both stationary measures vanish on $I$.

Since this argument applies to every
connected component of $\{s_2>0\}$,
we obtain $m_1=0$ on this set.
On $\{x>\ux:s_2(x)\leq0\}$, the
zero-flux identity and $s_1<0$ also
imply $m_1=0$.
Therefore,
$m_1((\ux,+\infty))=0$. The FPK equation with $j=1$ then gives
$m_2((\ux,+\infty))=0$. Thus both measures are concentrated at $\ux$. Writing $\mu_j=m_j(\{\ux\})$, the weak form of FPK equations and normalization yield
$\lambda_1\mu_1=\lambda_2\mu_2$ and $\mu_1+\mu_2=1$. 
We then obtain \cref{Eq: FPK boundary solution}.
\end{proof}

\begin{theorem}[Existence and uniqueness of a solution to the FPK equation]
\label{Thm: FPK uniqueness}
Let $0< r<\rho$. Then the FPK equation
\cref{Eq: weak FPK} admits a unique weak solution $(m_1,m_2)$. If $s_2(\ux)>0$, the solution is given by
\cref{Eq: def m}--\cref{Eq: boundary flux}, with
\begin{equation}\label{Eq: FPK normalization}
\kappa_2=
\left[
\frac1{\lambda_1}
+\int_{\ux}^{\widehat{x}}E(x)
\left(-\frac1{s_1(x)}+\frac1{s_2(x)}\right)dx
\right]^{-1}.
\end{equation}
\end{theorem}

\begin{proof}
The case  $s_2(\ux)=0$ has been proved in \cref{Prop: FPK degenerate}, therefore here we only consider the case $s_2(\ux)>0$. \par
We first prove existence. In the proof of \cref{Prop: FPK}, we have shown that \cref{Eq: FPK normalization}
defines a unique constant $\kappa_2>0$. Define $g_1,g_2$ by
\cref{Eq: g1}--\cref{Eq: g2} and set
$\mu_1=\kappa_2/\lambda_1$, $\mu_2=0$.
The corresponding measures are nonnegative and finite,
and their total mass equals one as in \cref{Eq: FPK mass one}.

Since $s_2g_2=\kappa_2E=-s_1g_1$,
\cref{Eq: FPK integrating factor derivative} yields
$$
 D(s_2g_2)=\lambda_1g_1-\lambda_2g_2
 \quad\text{on }(\ux,\widehat{x}).
$$
Moreover,
$$
 \lim_{x\downarrow\ux}s_2(x)g_2(x)
 =\kappa_2=\lambda_1\mu_1,
 \qquad
 \lim_{x\uparrow\widehat{x}}s_2(x)g_2(x)=0.
$$
Consequently, for every $\phi\in C_c^1([\ux,+\infty))$,
integration by parts gives
\begin{equation}\label{Eq: verify weak FPK}
\begin{aligned}
\int_{x\geq \ux} s_2(x)D\phi(x)\,dm_2
=-\kappa_2\phi(\ux)
 -\int_{\ux}^{\widehat{x}}
 (\lambda_1g_1-\lambda_2g_2)\phi\,dx=\lambda_2\int_{x\geq \ux}\phi\,dm_2
 -\lambda_1\int_{x\geq \ux}\phi\,dm_1.
\end{aligned}
\end{equation}
Thus \cref{Eq: weak FPK} holds with $j=2$. Since $s_1m_1+s_2m_2=0$ by construction,
the weak FPK equation also holds with $j=1$. This proves existence.\par
For uniqueness, let $(\widetilde m_1,\widetilde m_2)$ be any
other weak solution. From \cref{Prop: FPK}, the interior densities and boundary atom of $(\widetilde m_1,\widetilde m_2)$ have the same forms \cref{Eq: g1}--\cref{Eq: boundary flux}, with a positive constant
$\widetilde\kappa_2$ in place of $\kappa_2$. Normalization yields $\widetilde\kappa_2=\kappa_2$. Thus the two weak solutions coincide.
\end{proof}

\begin{proposition}[Continuity of aggregate wealth]
\label{Prop: Kr}
For every $0< r<\rho$, let
$(m_1^{(r)},m_2^{(r)})$ be the unique
stationary weak solution of
\cref{Eq: weak FPK}. Then the measures
$m_j^{(r)}$ depend weakly continuously
on $r$, for $j=1,2$.
Consequently, the aggregate wealth
\begin{equation}
\mathcal K[r]
=\sum_{j=1}^2
\int_{[\ux,+\infty)}x\,dm_j^{(r)}(x)
\end{equation}
is continuous on $(0,\rho)$.
\end{proposition}

\begin{proof}
Let $r_n\to r_0$, where $0< r_0<\rho$. For brevity, we write $m_j^n=m_j^{(r_n)}$ and $s_j^n=s_j^{(r_n)}$.
From \cref{Prop:s2 barx} we may choose $M>\ux$ such that $s_2^{(r_0)}(x)<0$ for all $x\geq M$.
We have shown in \cref{Lemma: stability r} that $s_2^{(r_n)}\to s_2^{(r_0)}$ locally uniformly, hence
$
s_2^{(r_n)}(M)<0
$
for all sufficiently large $n$.

If $s_2^{(r_n)}(\ux)>0$, the first zero
$\widehat{x}_n$ of $s_2^{(r_n)}$ satisfies
$\widehat{x}_n<M$, and \cref{Prop: s2 hatx}
implies that
$
\operatorname{supp}m_j^{(r_n)}
\subseteq[\ux,M].
$
If $s_2^{(r_n)}(\ux)=0$, the stationary
measures are concentrated at $\ux$.
Thus, in either case, the stationary
measures have a common compact support. Since the measures are nonnegative,
have total mass one, and share a common
compact support, there exists a subsequence,
not relabeled, such that
$
m_j^n\rightharpoonup\widetilde m_j,
$
where $(\widetilde m_1,\widetilde m_2)$
is a pair of nonnegative finite measures
supported in $[\ux,M]$ and having total
mass one.

For every test function
$\phi\in C_c^1([\ux,+\infty))$, the
weak FPK equation gives
\begin{equation}
\begin{aligned}
\lambda_j\int_{x\geq \ux}\phi\,dm_j^n
-\lambda_{\bar\jmath}
\int_{x\geq \ux}\phi\,dm_{\bar\jmath}^n=
\int_{x\geq \ux} s_j^n(x)D\phi(x)\,dm_j^n(x).
\end{aligned}
\end{equation}
Using convergence of $s_j^{(r_n)}$, we may pass to the limit and obtain
\begin{equation}
\begin{aligned}
\lambda_j\int_{x\geq \ux}\phi\,d\widetilde m_j
-\lambda_{\bar\jmath}
\int_{x\geq \ux}\phi\,d\widetilde m_{\bar\jmath}=
\int_{x\geq \ux} s_j^{(r_0)}(x)D\phi(x)
\,d\widetilde m_j(x).
\end{aligned}
\end{equation}

Thus $(\widetilde m_1,\widetilde m_2)$
is a stationary weak solution of the FPK system corresponding to $r_0$.
From \cref{Thm: FPK uniqueness}, the solution to this FPK system is unique, hence
$
\widetilde m_j=m_j^{(r_0)}.
$
Since every convergent subsequence has
the same limit, the whole sequence
converges weakly:
$
m_j^{(r_n)}
\rightharpoonup m_j^{(r_0)}.
$

Finally, since all these measures are
supported in the compact interval
$[\ux,M]$, weak convergence implies
\begin{equation}
\begin{aligned}
\mathcal K[r_n]
=\sum_{j=1}^2
\int_{[\ux,M]}x\,dm_j^{(r_n)}(x)\longrightarrow
\sum_{j=1}^2
\int_{[\ux,M]}x\,dm_j^{(r_0)}(x)=\mathcal K[r_0].
\end{aligned}
\end{equation}
This completes the proof.
\end{proof}

\section{Existence of stationary equilibria}
\begin{proposition}\label{Prop: s2 positive}
If $r=\rho$, then $s_2(x)>0$ for all $x\geq \ux$. 
\end{proposition}
\begin{proof}
  We first recall that the optimal consumption and saving policies are given by \cref{Eq: c FOC} and
$s_j(x)=\rho x+y_j-c_j(x)$. Let us define  $\mathcal{H}_{\min}(x,y_j)= \min_{p>0}\mathcal{H}(x,y_j,p)$, then 
  recall from \cref{Eq: min p} that 
  \beq\label{eq:10001}
  \begin{aligned}
    &\mathcal{H}_{\min}(x,y_j)=\mathcal{H}(x,y_j,p_{\min}(x, y_j))=-\rho  (\rho x+y_j)^{1-1/\psi},\\
    &{p}_{\min}(x,y_j)=\frac{\rho(1-\psi)}{\psi}(\rho x+y_j)^{-1/\psi}
    \end{aligned}
  \eeq
  Moreover, 
     \beq\label{eq:10006}
    D \mathcal{H}_{\min}(x,y_j)=\rho  p_{\min}(x,y_j).                   
  \eeq
In this proof we also set $a(x)>1$ as in \cref{Eq: def a}.\par
From \cref{Prop: s2boundary 2}, we know that $s_2(\ux)>0$ when $r=\rho$. We shall argue by contradiction and suppose that there exists
$\widehat{x}>\underline{x}$ such that
$$
s_2(\widehat{x})=0,\qquad
s_2(x)>0\quad\hbox{for all }
x\in[\underline{x},\widehat{x}).
$$

\paragraph{Step 1. A necessary condition at $\widehat{x}$.}
Let the function $Q_2$ be defined by
\begin{equation}
  \label{eq:10003}
\begin{aligned}
  Q_2(x)=
  \mathcal H(x,y_2,Dw_2(x))-\mathcal H_{\min}(x,y_2)=
  \mathcal H(x,y_2,Dw_2(x))
  -\mathcal H(x,y_2,p_{\min}(x,y_2))
\geq 0.
\end{aligned}
\end{equation}
The HJB equation \cref{Eq: HJB-w} with $j=2$ yields
\begin{equation}
  \label{eq:10004}
\begin{aligned}
   Q_2(x)
=\rho w_2(x)
+\theta\lambda_2(-w_2(x))
\left(a(x)^{1/\theta}-1\right)+\rho(\rho x+y_2)^{1-1/\psi}.
\end{aligned}
\end{equation}
It is clear from \cref{eq:10003} that $Q_2$ vanishes at $\widehat{x}$.  Moreover, since $Q_2$ is continuously
differentiable and attains its minimum at  $\widehat{x}>\underline x$, 
\begin{equation}
\label{Eq: Q2 first zero}
Q_2(\widehat{x})=DQ_2(\widehat{x})=0.
\end{equation}
Differentiating \cref{eq:10004} and using \cref{eq:10006} yields
\begin{equation}
\label{Eq: DQ2 r rho}
\begin{aligned}
DQ_2(x)
={}&
\underbrace{\left[\rho+\theta\lambda_2
+(1-\theta)\lambda_2a(x)^{1/\theta}\right]
(Dw_2(x)-p_{\min}(x,y_2))}_{(I)}\\
&+\lambda_2a(x)^{1/\theta-1}(-w_1(x))
\left[
\underbrace{\left(1-\theta+\theta a(x)^{-1/\theta}\right)
\frac{p_{\min}(x,y_2)}{-w_2(x)}
-\frac{Dw_1(x)}{-w_1(x)}
}_{(II)}\right].
\end{aligned}
\end{equation}
Evaluating \cref{Eq: DQ2 r rho} at $\widehat{x}$, recalling that $Dw_2(\widehat x)= p_{\min}(\widehat x, y_2)$  and using
\cref{Eq: Q2 first zero}, we infer that $(II)$ in \cref{Eq: DQ2 r rho} vanishes at $\widehat{x}$, i.e.
\begin{equation}
\label{Eq: gradient ratio r rho}
\frac{Dw_1(\widehat{x})}{Dw_2(\widehat{x})}
=(1-\theta)a(\widehat{x})+\theta a(\widehat{x})^{1-1/\theta}.
\end{equation}
Since $0<\theta<1$ and $a(\widehat{x})>1$, it follows from
the arithmetic-geometric inequality that
\[
(1-\theta)a(\widehat{x})+\theta a(\widehat{x})^{1-1/\theta}
>
a(\widehat{x})^{1-\theta}
\left(a(\widehat{x})^{1-1/\theta}\right)^\theta
=1.
\]
On the other hand, $
(1-\theta)a(\widehat{x})+\theta a(\widehat{x})^{1-1/\theta}
<a(\widehat{x})$.
Therefore,
\begin{equation}
\label{Eq: gradient ratio bounds r rho}
1<\frac{Dw_1(\widehat{x})}{Dw_2(\widehat{x})}<a(\widehat{x}).
\end{equation}
Note that  \cref{Eq: gradient ratio bounds r rho} implies that 
\begin{equation}
\label{Eq: Da positive r rho}
Da(\widehat{x})
=\frac{a(\widehat{x})Dw_2(\widehat{x})-Dw_1(\widehat{x})}{-w_2(\widehat{x})}
>0.
\end{equation}

\medskip
\noindent
\paragraph {Step 2.  The sign of $DQ_2(x)$ for $x<\widehat{x}$ sufficiently close to  $\widehat{x}$ .}

Since $s_2(x)>0$, we know $Dw_2(x)>p_{\min}(x,y_2)$ and the term $(I)$ of \cref{Eq: DQ2 r rho} is strictly positive
for all $x\in[\underline{x},\widehat{x})$.

We now aim at proving that the second term in \cref{Eq: DQ2 r rho}
is also positive for $x<\widehat{x}$ sufficiently close to $\widehat{x}$. By \cref{Eq: gradient ratio r rho}, it vanishes
at $\widehat{x}$. Since $-w_1>0$, we focus on studying the derivative of $(II)$. Differentiation yields
\begin{equation}
\label{Eq: derivative bracket r rho}
\begin{aligned}
&D\left[
\left(1-\theta+\theta a^{-1/\theta}\right)
\frac{p_{\min}(x, y_2)}{-w_2}
-\frac{Dw_1}{-w_1}
\right] (x)\\
={}&
-a^{-1/\theta-1}(x)Da(x)\frac{p_{\min}(x, y_2)}{-w_2(x)}+
\left(1-\theta+\theta a^{-1/\theta}(x)\right)
\frac{p_{\min}(x, y_2)}{-w_2(x)}
\left[
-\frac{\rho}{\psi(\rho x +y_2)}
+\frac{Dw_2(x)}{-w_2(x)}
\right]\\
{}&+
\frac{1}{-w_1(x)}
\left[
-D^2w_1(x)-\frac{(Dw_1(x))^2}{-w_1(x)}
\right].
\end{aligned}
\end{equation}

\begin{enumerate}
\item[(i)] 
The first term in the right-hand side of \cref{Eq: derivative bracket r rho} is strictly negative in view of
\cref{Eq: Da positive r rho}.
\item[(ii)] Let us now address the second term in the right-hand side of \cref{Eq: derivative bracket r rho}.
Observe first that, since $s_2(\widehat{x})=0$, the HJB equation satisfied by $w_2$ and $a(\widehat{x})>1$ yields
\begin{equation}
\label{Eq: w2 bound r rho}
c_2(\widehat{x})^{1-1/\psi}<-w_2(\widehat{x}).
\end{equation}
Now, since $Dw_2(\widehat{x})=p_{\min}(\widehat{x},y_2)$, it follows from \cref{Eq: w2 bound r rho} and
$c_2(\widehat{x})=\rho \widehat{x}+y_2$ that
\[
\frac{Dw_2(\widehat{x})}{-w_2(\widehat{x})}
<
\frac{\rho(1/\psi-1)}{\rho \widehat{x}+y_2},\quad 
-\frac{\rho}{\psi(\rho \widehat{x}+y_2)}
+\frac{Dw_2(\widehat{x})}{-w_2(\widehat{x})}
<-\frac{\rho}{\rho \widehat{x}+y_2}<0.
\]
Consequently,
the second term in the right-hand side of \cref{Eq: derivative bracket r rho} is negative for $x$ sufficiently close to  $\widehat x$.

\item[(iii)]There remains to investigate the third term in the right-hand side of \cref{Eq: derivative bracket r rho}.

Using $r=\rho$, \cref{Eq: c FOC}, \cref{Eq: gradient ratio bounds r rho}, and recalling
that $0<1-\psi<1$, we infer that
 that
\begin{equation}
1<\left(\frac{c_1(\widehat{x})}{c_2(\widehat{x})}\right)^{1-1/\psi} =\left(\frac{Dw_1(\widehat{x})}{Dw_2(\widehat{x})}\right)^{1-\psi}
<\frac{Dw_1(\widehat{x})}{Dw_2(\widehat{x})}\underbrace{<}_{\cref{Eq: gradient ratio bounds r rho}}a(\widehat{x})=\frac{-w_1(\widehat{x})}{-w_2(\widehat{x})}.
\end{equation}
Combining the latter inequality with
\cref{Eq: w2 bound r rho} yields
\begin{equation}
\label{Eq: w1 bound r rho}
c_1(\widehat{x})^{1-1/\psi}<-w_1(\widehat{x}).
\end{equation}
Recalling the HJB equation satisfied by $w_1$,
\begin{equation*}
-s_1(\widehat{x})Dw_1(\widehat{x})
={}\rho\left(-w_1(\widehat{x})-c_1(\widehat{x})^{1-1/\psi}\right)\\
+\theta\lambda_1(-w_1(\widehat{x}))
\left(1-a(\widehat{x})^{-1/\theta}\right),
\end{equation*}
it follows from \cref{Eq: w1 bound r rho} that
\begin{equation}
\label{Eq: s1 estimate r rho}
-s_1(\widehat{x})Dw_1(\widehat{x})
>\theta\lambda_1(-w_1(\widehat{x}))
\left(1-a(\widehat{x})^{-1/\theta}\right)>0.
\end{equation}
From \cref{Thm: s1 leq 0} and \cref{Prop: Euler}, we have
\begin{align*}
s_1(\widehat{x})D^2w_1(\widehat{x})
={}&\lambda_1
\left[\theta+(1-\theta)a^{-1/\theta}(\widehat{x})\right]Dw_1(\widehat{x})
-\lambda_1a^{1-1/\theta}(\widehat{x})Dw_2(\widehat{x})\\
={}&\theta\lambda_1(1-a^{-1/\theta}(\widehat{x}))Dw_1(\widehat{x})
+\lambda_1a^{-1/\theta}(\widehat{x})(Dw_1(\widehat{x})-a(\widehat{x})Dw_2(\widehat{x})).
\end{align*}
Then, \cref{Eq: gradient ratio bounds r rho} yields
\[
s_1(\widehat{x})D^2w_1(\widehat{x})
<
\theta\lambda_1
\left(1-a(\widehat{x})^{-1/\theta}\right)Dw_1(\widehat{x}).
\]
From \cref{Thm: s1 leq 0} we know $s_1(\widehat{x})<0$, combining this inequality with
\cref{Eq: s1 estimate r rho} yields
\begin{equation*}
-D^2w_1(\widehat{x})
<
\frac{\theta\lambda_1
\left(1-a(\widehat{x})^{-1/\theta}\right)Dw_1(\widehat{x})}
{-s_1(\widehat{x})}<
\frac{(Dw_1(\widehat{x}))^2}{-w_1(\widehat{x})}.  
\end{equation*}
Therefore, the third term in the right-hand side of \cref{Eq: derivative bracket r rho} is negative for $x$ sufficiently close to $\widehat x$. 

\end{enumerate}
We have proved that
\begin{equation}
\label{Eq: derivative bracket negative r rho}
\left.
D\left[
\left(1-\theta+\theta a^{-1/\theta}\right)
\frac{p_{\min}}{-w_2}
-\frac{Dw_1}{-w_1}
\right]\right|_{x=\widehat{x}}<0.
\end{equation}
We deduce from \cref{Eq: gradient ratio r rho} and \cref{Eq: derivative bracket negative r rho} that
\[
\left(1-\theta+\theta a(x)^{-1/\theta}\right)
\frac{p_{\min}(x,y_2)}{-w_2(x)}
-\frac{Dw_1(x)}{-w_1(x)}>0
\]
for $x<\widehat{x}$ sufficiently close to $\widehat{x}$.

It follows from \cref{Eq: DQ2 r rho} that
$DQ_2(x)>0$ for $x<\widehat{x}$ sufficiently close to
$\widehat{x}$.

\medskip
\noindent
\paragraph{Step 3. The  contradiction with the
nonnegativity of $Q_2$.}

 Together with $Q_2(\widehat{x})=0$, Step 2 implies
$Q_2(x)<0$ if $x<\widehat x$ is sufficiently close to $\widehat x$,
which contradicts the nonnegativity of $Q_2$. Hence,  $\widehat{x}$ cannot exist, and the
proof is complete.
\end{proof}
Using \cref{Prop: s2 positive}, we can establish the following two results by adapting the arguments
developed for the late-resolution regime in \cite[Proposition 5.2 and Appendix B]{achdou2026continuous}.
\begin{proposition}\label{Prop: sj asmp}
Assume that $r=\rho$. As $x\to +\infty$, 
\beq\label{Eq: sj asmp}
   \begin{aligned}
  &s_j(x)\\
  ={}&\frac{\lambda_j(y_j-y_{\bar \jmath})}{\rho+\lambda_j+\lambda_{\bar \jmath}}+o(1)\\
  ={}&\frac{\g (1+\p)\lambda_j(y_{\bar \jmath}-y_j)^2}{2(\rho+\lambda_j+\lambda_{\bar \jmath})}\left[1-\frac{\lambda_j\lambda_{\bar \jmath}+\lambda_{\bar \jmath}^2+\rho \lambda_j}{(\rho+\lambda_j+\lambda_{\bar \jmath})^2}-\frac{\lambda_j}{(\rho+\lambda_j+\lambda_{\bar \jmath})}\right](\rho x+y_j)^{-1}\\
&+\frac{\lambda_j(y_j-y_{\bar \jmath})}{\rho+\lambda_j+\lambda_{\bar \jmath}}+o((\rho x+y_j)^{-1}).
   \end{aligned}
  \eeq
\end{proposition}

\begin{proposition}\label{Prop: no sol FPK}
Assume that $r=\rho$. Let $(w_1,w_2)$ be the solution to the HJB system \cref{Eq: HJB-w}
and let $(s_1,s_2)$ be the associated optimal saving policies. Then the FPK system
\cref{Eq: FP m} does not admit a weak solution in the sense of \cref{Def: FPK sol weak}.
\end{proposition}
In the next result, we show $\mathcal{K}[r]$ tends to infinity as $r\to \rho$.
\begin{proposition}\label{Prop: K diverges}
We have 
\begin{equation}\label{Eq: K diverges}
\lim_{r\uparrow\rho}\mathcal K[r]=+\infty.
\end{equation}
\end{proposition}
\begin{proof}
Suppose otherwise. Then there exist a
constant $C>0$ and a sequence
$r_n\uparrow\rho$ such that
$
\mathcal K[r_n]\leq C.
$
Let $(m_1^n,m_2^n)$ be the weak solution to the FPK system, corresponding to $r_n$. Since $x\geq\ux$ and the total mass is one,
$$
\sum_{j=1}^2\int_{[\ux,+\infty)}
(x-\ux)\,dm_j^n(x)
=\mathcal K[r_n]-\ux\leq C-\ux.
$$
Thus, for every $R>\ux$,
$$
\sum_{j=1}^2m_j^n([R,+\infty))
\leq\frac{C-\ux}{R-\ux}.
$$
The sequence of probability measures
is therefore tight. By Prokhorov's
theorem, after extracting a subsequence,
we have
$
m_j^n\rightharpoonup\widetilde m_j,
$
where $(\widetilde m_1,\widetilde m_2)$
is a pair of nonnegative measures with
total mass one.
From \cref{Lemma: stability r},
$
s_j^{(r_n)}\to s_j^{(\rho)}$ {locally uniformly}. Passing to the limit in the weak formulation \cref{Eq: weak FPK} yields, for every
$\phi\in C_c^1([\ux,+\infty))$,
$$
\begin{aligned}
\lambda_j\int_{x\geq \ux}\phi\,d\widetilde m_j
-\lambda_{\bar\jmath}
\int_{x\geq \ux}\phi\,d\widetilde m_{\bar\jmath}=
\int_{x\geq \ux} s_j^{(\rho)}(x)D\phi(x)
\,d\widetilde m_j(x).
\end{aligned}
$$
Thus $(\widetilde m_1,\widetilde m_2)$
is a stationary weak solution of the FPK equation with $r=\rho$.

This contradicts the previously established
nonexistence of stationary probability
solutions when $r=\rho$.
Hence \cref{Eq: K diverges} follows.
\end{proof}
We now establish the existence of solutions to the stationary mean field game systems associated with the Aiyagari and Huggett models.
\begin{theorem}[Existence of a stationary equilibrium in the Aiyagari model]\label{Thm: Aiyagari}
Suppose 
\beq\label{Eq: cond exis}
  \frac{\rho}{\theta \lambda_2}>\lc \frac{y_2}{y_1}\rc^{\frac{1}{\theta \p}}-1.
\eeq
There exists a solution to the Aiyagari model \cref{MFG}-\cref{Aiyagari} with the equilibrium interest rate $r^*$ such that $0<r^*<\rho$. 
\end{theorem}

\begin{proof}
We seek $r^*\in(0,\rho)$ such that
$\mathcal K[r^*]=\mathcal K_d[r^*]$.\par
\textit{Step 1. Capital supply is below demand for sufficiently small interest rates.} By \cref{Eq: cond exis}, there exists
$r_-\in(0,\rho)$ such that 
$$
\rho-r_--\theta\lambda_2
\left[
\left(\frac{r_-\ux+y_2}{r_-\ux+y_1}\right)^{
\frac{1}{\theta\p}}-1
\right]>0.
$$
By \cref{Prop: s2 leq 0}, the saving
policies corresponding to $r_-$ satisfy
$
s_2^{(r_-)}(\ux)=0.
$
From \cref{Prop: FPK degenerate}, the unique weak solution of the FPK equation is
$$
m_1^{(r_-)}
=\frac{\lambda_2}{\lambda_1+\lambda_2}
\delta_{\ux},
\qquad
m_2^{(r_-)}
=\frac{\lambda_1}{\lambda_1+\lambda_2}
\delta_{\ux}.
$$
Consequently,
$
\mathcal K[r_-]=\ux<0<\mathcal K_d[r_-],
$
and therefore
\begin{equation}\label{Eq: excess low}
\mathcal K[r_-]-\mathcal K_d[r_-]<0.
\end{equation}

\textit{Step 2. Capital supply is above demand
for sufficiently large interest rates.} Since $\mathcal K_d$ is decreasing,
$$
\mathcal K_d[r]\leq\mathcal K_d[r_-],
\qquad r\geq r_-.
$$
By \cref{Eq: K diverges}, we can choose
$r_+\in(r_-,\rho)$ such that
$
\mathcal K[r_+]>\mathcal K_d[0]
\geq\mathcal K_d[r_+].
$
Therefore,
\begin{equation}\label{Eq: excess high}
\mathcal K[r_+]-\mathcal K_d[r_+]>0.
\end{equation}

\textit{Step 3. Existence of an equilibrium.} From \cref{Prop: Kr}, aggregate wealth $\mathcal K[r]$ is continuous on $[r_-,r_+]$. Since $\mathcal K_d[r]$ is also continuous, the function
$
r\longmapsto\mathcal K[r]-\mathcal K_d[r]
$
is continuous on $[r_-,r_+]$.

Combining \cref{Eq: excess low}
and \cref{Eq: excess high}, the
intermediate value theorem yields
$r^*\in(r_-,r_+)$ such that
$
\mathcal K[r^*]=\mathcal K_d[r^*].
$
\end{proof}

\begin{theorem}[Existence of a stationary equilibrium in the Huggett model]
\label{Thm: Huggett}
Suppose that \cref{Eq: cond exis} holds. Then, for any prescribed net asset supply $B\geq 0$,
there exists a solution to the stationary MFG system consisting of $(i)$ and $(ii)$ in \cref{MFG}
and the market-clearing condition \cref{Huggett}, with an equilibrium interest rate $r^*\in(0,\rho)$.
\end{theorem}

\begin{proof}
As shown in {\it{Step 1}} of the proof of \cref{Thm: Aiyagari}, there exists $r_-\in(0,\rho)$ such that
$\mathcal K[r_-]=\ux<0\leq B$.
From \cref{Prop: K diverges}, we may choose $r_+\in(r_-,\rho)$ such that $\mathcal K[r_+]>B$.
Since $\mathcal K$ is continuous on $(0,\rho)$
by \cref{Prop: Kr}, the intermediate value theorem yields the existence of $r^*\in(r_-,r_+)$ such that
$\mathcal K[r^*]=B$.
\end{proof}
\begin{appendices}
\section{Asymptotic analysis near $x=\ux$}
Recall that $w_j=-((1-\g)v_j)^{\theta}$ is concave and increasing. The pair $(w_1,w_2)$ satisfies \cref{Eq: HJB-w}.\\
\medskip\noindent\textit{Step 1: the leading term.} From \cref{Eq: c FOC} and the continuity of $Dw_1$ we infer
\begin{equation}\label{Eq: c1 ux}
c_1(\ux)=\left(\frac{Dw_1(\ux)}{\rho(\p^{-1}-1)}\right)^{-\p}.
\end{equation}
Since $s_1(\ux)=0$, \cref{Eq: c1 ux} gives
\beq\label{Eq: Dw1 ux}
Dw_1(\ux)=\rho(\p^{-1}-1)(r\ux+y_1)^{-\p^{-1}}.
\eeq
For $x>\ux$ we write
\beq\label{Eq: Dw1 q1}
Dw_1(x)=\rho(\p^{-1}-1)(r\ux+y_1)^{-\p^{-1}}+q_1(x).
\eeq
Then $q_1(\ux)=0$ and $q_1\to0$. Since $s_1(x)<0$ for $x>\ux$, we have
$$
Dw_1(x)<p_{\min}(x,y_1)<p_{\min}(\ux,y_1)=Dw_1(\ux),
$$
hence $q_1(x)<0$ for $x>\ux$. Moreover $D^2w_1=Dq_1$ exactly.

\medskip\noindent\textit{Step 2: the savings rate.} From \cref{Eq: c FOC} and \cref{Eq: Dw1 q1}, for $x>\ux$, 
$$
c_1(x)=(r\ux+y_1)\Big(1+\frac{q_1(x)}{Dw_1(\ux)}\Big)^{-\p}=r\ux+y_1-\p\,\frac{r\ux+y_1}{Dw_1(\ux)}\,q_1(x)+O(q_1^2(x)),
$$
hence
\beq\label{Eq: s1 ux w}
s_1(x)=r(x-\ux)+\frac{\p^{2}(r\ux+y_1)^{1+\p^{-1}}}{\rho(1-\p)}\,q_1(x)+o(q_1(x)).
\eeq

\medskip\noindent\textit{Step 3: the differentiated equation.} for $x>\ux$ we recall from \cref{Eq: Dw} that
\beq\label{Eq: s1 D2w}
s_1(x)D^2w_1(x)=(\rho-r)Dw_1(x)-\lambda_1DR_1(x),
\eeq
where $DR_1(x)$ is given by \cref{Eq: DR1}. Since $w_j$ and $Dw_j$ are continuous at $\ux$, the limit
\beq\label{Eq: varkappa}
\varkappa:=\lim_{x\to\ux}s_1(x)D^2w_1(x)=(\rho-r)Dw_1(\ux)-\lambda_1DR_1(\ux)
\eeq
exists. From \cref{Lemma: varrho a}, \cref{Lemma: Dw1 Dw2}, \cref{Eq: DR1} and $w_2(\ux)>w_1(\ux)$, we know $DR_1(\ux)<0$, therefore \cref{Eq: varkappa} yields $\varkappa>0$. Thus, from \cref{Eq: s1 D2w} and $D^2w_1=Dq_1$,
\beq\label{Eq: s1Dq1 w}
s_1(x)Dq_1(x)=\varkappa+(\rho-r)q_1(x)-\lambda_1\big(DR_1(x)-DR_1(\ux)\big)=\varkappa+o(1).
\eeq

\medskip\noindent\textit{Step 4: the square-root law.} Let $Q_1:=q_1^2$, so $Q_1(\ux)=0$ and $DQ_1=2q_1Dq_1$. From \cref{Eq: s1 ux w}, \cref{Eq: s1Dq1 w},
$$
\underbrace{r(x-\ux)Dq_1}_{<0}+\frac{\p^{2}(r\ux+y_1)^{1+\p^{-1}}}{\rho(1-\p)}\frac{DQ_1}{2}+o(DQ_1)=\varkappa+o(1).
$$
Since $s_1<0$ and $s_1Dq_1\to\varkappa>0$, we have $Dq_1<0$. For $x-\ux$ sufficiently small such that $\varkappa+o(1)\geq \varkappa/2$,
$$
DQ_1(x)>\frac{\rho(1-\p)\varkappa}{\p^{2}(r\ux+y_1)^{1+\p^{-1}}},\quad Q_1(x)\geq \frac{\rho(1-\p)\varkappa}{\p^{2}(r\ux+y_1)^{1+\p^{-1}}}(x-\ux),
$$
which yields $x-\ux=O(Q_1)=o(q_1)$. Therefore $r(x-\ux)Dq_1=o(DQ_1)$, and
$$
Q_1(x)=\frac{2\rho(1-\p)\,\varkappa}{\p^{2}(r\ux+y_1)^{1+\p^{-1}}}(x-\ux)+o(x-\ux).
$$
Consequently, as $x\to\ux$,
$$
Dw_1(x)=\rho(\p^{-1}-1)(r\ux+y_1)^{-\p^{-1}}-\sqrt{\frac{2\rho(1-\p)\,\varkappa\,(x-\ux)}{\p^{2}(r\ux+y_1)^{1+\p^{-1}}}}+o(\sqrt{x-\ux}),
$$
and, inserting this in \cref{Eq: s1 ux w} (recall $x-\ux=o(q_1)$),
\beq\label{Eq: expansion s1}
s_1(x)=-\sqrt{\frac{2\,\varkappa\,\p^{2}(r\ux+y_1)^{1+\p^{-1}}}{\rho(1-\p)}\,(x-\ux)}+o(\sqrt{x-\ux}).
\eeq

\medskip
\begin{remark}[Relation with the boundary expansion in \cite{achdou2026continuous}]\label{Rem: kappa}
We know from \cite[Appendix C]{achdou2026continuous} that in the preference for late resolution regime ($\theta>1$), 
\beq\label{Eq: expansion s1 v}
s_1(x)=-\sqrt{\frac{2\p}{\rho}(r\ux+y_1)^{1+\p^{-1}}\big((1-\g)v_1(\ux)\big)^{\theta-1}\varkappa_v\,(x-\ux)}+o(\sqrt{x-\ux})
\eeq
where $v_1$ is the solution of \cref{HJB} with $j=1$ and 
$$\varkappa_v:=\lim_{x\to\ux}s_1D^2v_1>0.$$ 
We claim that \cref{Eq: expansion s1} and \cref{Eq: expansion s1 v} are indeed equivalent by showing 
\beq\label{Eq: kappa v}
\varkappa=\lim_{x\to\ux}s_1D^2w_1=\theta(\g-1)\big((1-\g)v_1(\ux)\big)^{\theta-1}\,\varkappa_v .
\eeq
Since $w_1=-((1-\g)v_1)^{\theta}$,
\beq\label{Eq: Dw Dv}
Dw_1=\theta(\g-1)\big((1-\g)v_1\big)^{\theta-1}Dv_1 .
\eeq
The factor $\theta(\g-1)((1-\g)v_1)^{\theta-1}$ is positive and continuous on $[\ux,\infty)$. Near $\ux$ it is bounded and bounded away from $0$, because $v_1$ is continuous and $(1-\g)v_1>0$.
For $x>\ux$, differentiating \cref{Eq: Dw Dv} yields 
$$
D^2w_1=\theta(\g-1)\big((1-\g)v_1\big)^{\theta-1}D^2v_1\;-\;\theta(\theta-1)(\g-1)^2\big((1-\g)v_1\big)^{\theta-2}(Dv_1)^2 .
$$
Multiply by $s_1$ and let $x\to\ux$. In the second term, $((1-\g)v_1)^{\theta-2}$ and $Dv_1$ stay bounded near $\ux$, while $s_1\to0$. So that term tends to $0$. In the first term, $((1-\g)v_1)^{\theta-1}\to((1-\g)v_1(\ux))^{\theta-1}$ by continuity of $v_1$, and $s_1D^2v_1\to \varkappa_v$. We have therefore deduced \cref{Eq: kappa v}. 
\end{remark}

\end{appendices}

\bigskip
\noindent {\bf Acknowledgment.}
Yves Achdou was partially supported by the ANR (Agence Nationale de la Recherche) through project ANR-22-CE40-0010-01 and by the chair Finance and Sustainable Development and FiME Lab (Institut Europlace de Finance).\par 
Claude (Anthropic) and ChatGPT (OpenAI) assisted with some derivations and numerical checks of the formulas. The authors assume responsibility for all content.

\small
\begingroup
\hypersetup{hidelinks}
\urlstyle{same}

\endgroup
\end{document}